\documentclass[12pt]{amsart}

\usepackage{iftex}
\ifXeTeX
\else\ifPDFTeX
\else\ifLuaTeX
\else
  \PassOptionsToPackage{dvipdfmx}{graphics}
  \PassOptionsToPackage{dvipdfmx}{graphicx}
  \PassOptionsToPackage{dvipdfmx}{xcolor}
\fi\fi\fi

\usepackage{graphics,graphicx}
\usepackage{tikz-cd}
\usetikzlibrary{calc}

\usepackage{dynkin-diagrams}

\usepackage{dsfont}

\usepackage{xcolor}

\usepackage{enumitem}

\usepackage{booktabs}

\usepackage{esint}

\usepackage[a4paper]{geometry}
\usepackage[utf8]{inputenc}
\usepackage[T1]{fontenc}

\usepackage{url}
\usepackage{braket}

\usepackage{amssymb,amsmath,amsthm}

\ifXeTeX
  \usepackage[backref=page,colorlinks=true,allcolors=blue]{hyperref}
\else\ifPDFTeX
  \usepackage[backref=page,colorlinks=true,allcolors=blue]{hyperref}
\else\ifLuaTeX
  \usepackage[backref=page,colorlinks=true,allcolors=blue]{hyperref}
\else
  \usepackage[dvipdfmx,backref=page,colorlinks=true,allcolors=blue]{hyperref}
\fi\fi\fi

\newtheorem{thm}{Theorem}[section]
\newtheorem{cor}[thm]{Corollary}
\newtheorem{lem}[thm]{Lemma}
\newtheorem{prop}[thm]{Proposition}

\theoremstyle{definition}
\newtheorem{defn}[thm]{Definition}
\newtheorem{rem}[thm]{Remark}
\newtheorem{exa}[thm]{Example}

\newtheorem{conj}[thm]{Conjecture}

\numberwithin{equation}{section} \numberwithin{thm}{section}
\newcommand{\bs}{\boldsymbol}

\newcommand{\mapright}[1]{\smash{\mathop{   \hbox to 0.7cm{\rightarrowfill}}
 \limits^{#1}}}

\newcommand{\Z}{\ensuremath{\mathbb{Z}}}

\newcommand{\R}{\ensuremath{\mathbb{R}}}

\newcommand{\Vol}{\ensuremath{\mathrm{Vol}}}

\newcommand{\restrict}[2]{\ensuremath{\left. #1 \right|_{#2}}}

\newcommand{\conv}{{\rm conv}}

\input xy
\xyoption{all}

\begin{document}

\title[Quantized semistable decompositions via secondary polytopes]{Quantized semistable decompositions and external-boundary localization via secondary polytopes}

\author{Naoto Yotsutani}
\address{Department of Mathematics, Faculty of Science, Shizuoka University, $836$ Ohya, Suruga-ku, Shizuoka-shi, Shizuoka, $422$-$8529$, Japan}
\email{yotsutani.naoto@shizuoka.ac.jp}

\address{IMAG, Universit\'{e} de Montpellier, $499$-$554$ Rue du Truel $9$, $34090$ Montpellier, France}
\email{naoto.yotsutani@umontpellier.fr}

\makeatletter
\@namedef{subjclassname@2020}{%
\textup{2020} Mathematics Subject Classification}
\makeatother


\date{\today}

\begin{abstract}
We construct a finite-dimensional semistable decomposition associated with the shortest-GKZ vector of a marked lattice polytope. 
Using local GKZ vectors, we introduce allocation weights that distribute the mass assigned to lattice points lying on shared walls 
and yield exact weighted relative Chow-semistability inequalities on the cells of the canonical regular subdivision.
We then study the asymptotic behavior of the corresponding local lattice-discrepancy functionals. 
Under a uniform bound for the normalized shortest-GKZ functions and a nondegenerate Hausdorff convergence hypothesis 
for subdivisions with a fixed number of maximal cells, we prove that each local discrepancy converges to the boundary measure 
supported on the external part of the corresponding limiting cell. 
This result provides a precise finite-dimensional approximation to the semistable decomposition 
associated with the optimal destabilizing function of a relatively K-unstable toric variety.
\end{abstract}

\maketitle
%\markboth{\shorttitle}{\shorttitle}.  
\tableofcontents

%Sec1
\section{Introduction}\label{sec:Intro}
The relationship between the existence of constant scalar curvature K\"ahler metrics and finite-dimensional geometric invariant theory is a central theme in K\"ahler geometry. 
For a polarized variety, K-stability is formulated in terms of degenerations and their asymptotic weights, whereas Chow stability concerns the finite-dimensional projective embeddings determined by high tensor powers of the polarization. 
One therefore expects suitable Chow-theoretic objects at level \(k\) to approximate the corresponding K-stability objects as \(k\to\infty\), which is so-called quantization problem. 
For toric varieties, this quantization problem admits a convex-geometric formulation in terms of convex functions on the moment polytope and their associated Donaldson-Futaki invariants \cite{Don02}.
%Moreover, in the toric setting, the relation between relative Chow stability and relative K-stability can be 
%expressed explicitly in terms of lattice weights and convex functions; see for example, \cite{Ono11, YZ19}.
 
Let \(P\subset\R^n\) be a full-dimensional lattice polytope, equipped with Lebesgue measure \(dx\) and the boundary measure \(d\sigma\), normalized on each facet by its affine lattice. In the relatively K-unstable case, Sz\'ekelyhidi \cite{Sze08} constructed an optimal destabilizing function
\[
\Theta_P\colon P\longrightarrow\R.
\]
The concave function \(\Theta_P\) records the optimal destabilizing contribution detected by convex test functions.
It is also related to the limiting behavior of the Calabi flow in the unstable case. 
If \(\Theta_P\) is piecewise affine, its maximal domains of affinity determine a canonical decomposition of \(P.\)
Although \(P\) is relatively \(K\)-unstable, each such domain \(Q\) satisfies a relatively \(K\)-semistability inequality of the form
\[
\int_{\partial Q\cap\partial P}\eta\,d\sigma
\geq
\int_{Q}\eta\,\Theta_P\,dx
\]
for every convex test function \(\eta.\) In particular, the boundary term is supported only on the external boundary \(\partial Q \cap \partial P,\) 
and no boundary measure is assigned to facets shared by adjacent domains. 
%Moreover, the semistability inequality for a cell involves only the portion of its boundary lying on \(\partial P\); the internal walls carry no boundary term. 
The following theorem makes this canonical decomposition precise and motivates the finite-dimensional analogue constructed in this paper.
 
%Thm
\begin{thm}[\cite{Sze08}]\label{thm:Gabor}
Let \(P\subset M_\R\) be an \(n\)-dimensional relatively K-unstable lattice polytope, and suppose that
\(\Theta_P\) is piecewise affine. Let \(Q\) be a maximal subpolytope on which \(\Theta_P\) is affine.
Then \(Q\) is relatively K-semistable in the sense that %the following inequality holds for any convex function \(\eta\): 
\begin{equation*}
\int_{\partial Q\cap\partial P}\eta\,d\sigma
\geq
\int_{Q}\eta\,\Theta_P\,dx.
\end{equation*}
for every continuous convex function \(\eta\).
\end{thm}

Throughout the paper, we mainly focus on a relatively K-unstable polytope \(P\).
A finite-dimensional counterpart of this picture is provided by {\emph{secondary polytopes}}, as developed in \cite[Chapter 7]{GKZ94}. 
At quantization level \(k\), consider the marked polytope 
\(
(P,P_k),\) where \(P_k:=P\cap ({\Z}/{k})^n 
\) and its secondary polytope \(\Sigma_{\mathrm{sec}}(P_k)\). 
The vertices of the secondary polytope are the GKZ vectors associated with regular triangulations of \((P,P_k)\), while its faces correspond to regular polyhedral subdivisions. 
Thus, secondary polytopes record both the combinatorics of subdivisions and the finite-dimensional Chow-theoretic data of the associated polarized toric variety. Recently, Li--Sheng--Yao \cite{LSY26} identified the maximal Chow destabilizer at level \(k\) with the {\emph{shortest-GKZ vector}} (sGKZ)
\[ 
\sigma_k\in\Sigma_{\mathrm{sec}}(P_k), 
\] 
namely, the minimum-norm point of the secondary polytope. This is a toric convex-geometric realization of the general optimal-destabilizer principle 
in geometric invariant theory; see \cite{Kem78} for the classical GIT argument. 
The convex envelope \(\sigma_k^{\vee}\) determines a canonical regular subdivision 
\[ 
\mathcal S(\sigma_k) =\{Q_{1,k},\ldots,Q_{r_k,k}\} 
\] 
of \(P\). 
The following asymptotic formula describes how the envelopes recover \(\Theta_P\) on the interior of \(P\).
%Thm
\begin{thm}[Li, Sheng, and Yao {\cite[Theorem~4]{LSY26}}]\label{thm:LSY}
Let \(P\) be an \(n\)-dimensional Delzant lattice polytope and \(V=\Vol(P)\). At any point \(x\in \mathrm{Int} P\), we have
\begin{equation*}
Vk^n\sigma_k^{\vee}(x)=1-\frac{\Theta_P(x)}{2k}+o\left( \frac{1}{k}\right).
\end{equation*}
\end{thm}

In this sense, the sGKZ vectors give a quantization of the optimal destabilizing function for K-stability. 
This construction suggests that the canonical decomposition cells \(Q_{i,k}\) are expected to constitute a finite-dimensional approximation to the maximal affine pieces of \(\Theta_P\). 
The global convergence of the destabilizing functions, however, does not by itself imply a cellwise convergence statement. 
There are two separate issues. 
First, the cells are not disjoint at the level of lattice points: 
a lattice point on a common wall belongs simultaneously to all cells meeting along that wall. 
To avoid counting its contribution more than once, we must specify how its contribution to the global GKZ vector is divided among those cells.
Second, even if the sum of the local lattice discrepancies converges to the boundary measure $d\sigma$ on $\partial P$, this does not exclude the possibility that the individual discrepancies acquire nonzero signed limits on internal walls. 
Consequently, a global Euler--Maclaurin formula \cite{Tat11, KSW07} does not automatically yield the desired semistability inequality for each limiting cell. 

The first issue is resolved by an allocation obtained from {\emph{local GKZ vectors}}. 
Each global triangulation \(\mathcal T_{\alpha,k}\) refining \(\mathcal S(\sigma_k)\) induces a triangulation \(\mathcal T_{\alpha,k}^{(i)}\)
of the cell \(Q_{i,k}\), and hence a local GKZ vector \(g^{\mathrm{loc}}_{\mathcal T_{\alpha,k}^{(i)}}\). See section \ref{sec:Quantized} for the detailed terminologies.
We then define \(\tau_{i,k}\) to be their weighted average:
\[
\tau_{i,k} := \sum_{\alpha=1}^{N_k} \lambda_{\alpha,k}\, g^{\mathrm{loc}}_{\mathcal T_{\alpha,k}^{(i)}}.
\]
Additivity of simplex volumes yields 
\[ 
\sigma_k(\bs a) =\sum_{i:\,a\in Q_{i,k}} \frac{\Vol(Q_{i,k})}{\Vol(P)}\,\tau_{i,k}(\bs a), \qquad \bs a\in P_k. 
\] 
This leads to {\emph{allocation weights}} 
\[ 
w_{i,k}(\bs a) :=\frac{\Vol(Q_{i,k})\,\tau_{i,k}(\bs a)} {\Vol(P)\,\sigma_k(\bs a)}, 
\] 
which satisfy 
\[ 
0\leq w_{i,k}(\bs a)\leq 1, \qquad \sum_{i:\,\bs a\in Q_{i,k}}w_{i,k}(\bs a)=1. 
\] 
With this allocation, every cell satisfies an exact weighted relative Chow semistability inequality.

The second issue is the main analytic problem addressed in the paper.
To each cell we associate a rescaled weighted lattice-discrepancy functional $B_{i,k}$; see Definition \ref{def:LocalLattice}. 
For each continuous convex function \(\eta\) on \(P\), the global two-term lattice-sum formula \cite[Appendix A, (A.1)]{LSY26} gives  
\[ 
\sum_i B_{i,k}(\eta) \longrightarrow \int_{\partial P}\eta\,d\sigma. 
\] 
On the other hand, convergence of the sGKZ functions alone does not automatically imply convergence of each individual cell to a maximal affine piece of $\Theta_P$; this requires separate control of the subdivisions.
The conjectural picture motivating the present work can therefore be stated as follows. 
\begin{conj}[Quantized semistable decomposition conjecture] 
Let \(A=P_k\) and let \(\sigma_k\in\Sigma_{\mathrm{sec}}(P_k) \) be the sGKZ vector. Consider a canonical regular subdivision
\[ 
\mathcal S(\sigma_k) =\{Q_{1,k},\ldots,Q_{r_k,k}\}. 
\] 
Then each cell $Q_{i,k}$, endowed with the boundary measure 
\[ 
d\sigma_{i,k} = 
\begin{cases} d\sigma,&\text{on }\partial Q_{i,k}\cap\partial P,\\ 
0,&\text{on }\partial Q_{i,k}\setminus\partial P, \end{cases} 
\] 
should satisfy an appropriate relative Chow-semistability condition. 
Moreover, if the sequence $\sigma_k$ converges in the sense of Theorem \ref{thm:LSY}, then, after passing to a subsequence, 
\[ 
Q_{i,k}\longrightarrow Q_i, 
\] 
where the \(Q_i\) are precisely the maximal affine pieces of \(\Theta_P\), 
and the quantized semistability inequalities should converge to 
\[ 
\int_{\partial Q_i\cap\partial P}\eta\,d\sigma \geq \int_{Q_i}\eta\,\Theta_P\,dx 
\] 
for every continuous convex function $\eta$. 
\end{conj} 
This conjecture would give a finite-dimensional analogue of a Harder--Narasimhan
decomposition for Chow instability, in the spirit of the relation between the Harder--Narasimhan stratification and the Yang-Mills functional \cite{AB83}, 
as well as the optimal destabilizer principle in GIT \cite{Kem78}.
The purpose of the present paper is to isolate the above two issues and prove the second statement under explicit compactness and nondegeneracy assumptions.
%Thm
\begin{thm}[See Theorem \ref{thm:main}]
Let \(P\) be an \(n\)-dimensional relatively K-unstable Delzant lattice polytope and \(V=\Vol(P)\).
Define
\(
\theta_k:=2k(1-Vk^n\sigma_k^{\vee}).
\)
Assume that, along the sequence under consideration,
\begin{itemize}
\item \(\sup_k\|\theta_k\|_{L^\infty(P)}<\infty\);
\item the subdivisions have a fixed finite number of maximal cells,
  \[
  \mathcal S(\sigma_k)=\{Q_{1,k},\ldots,Q_{r,k}\};
  \]
\item \(Q_{i,k}\to Q_i\) in Hausdorff distance, where the \(Q_i\) are full-dimensional polytopes forming a face-to-face subdivision of \(P\).
\end{itemize}
Then the local lattice-discrepancy functional defined in Definition \ref{def:LocalLattice} satisfies 
\begin{equation*}
B_{i,k}(\eta)\longrightarrow
\int_{\partial Q_i\cap\partial P}\eta\,d\sigma
\end{equation*}
for every fixed continuous convex \(\eta\) on \(P\), and also for every smooth test function defined near \(P\).
\end{thm}

We first prove the convergence for smooth test functions. 
Up to an error tending to zero, each discrepancy is represented by integration against a signed measure \(\nu_{i,k}\) supported in an \(O(k^{-1})\)-neighborhood 
of \(\partial Q_{i,k}\). Uniform boundary-layer estimates yield subsequential weak-\({}^*\) limits \(\nu_i\) supported on \(\partial Q_i,\) 
and the global two-term lattice-sum formula gives
\[
\sum_i\nu_i=d\sigma.
\]
On a common internal facet, this identity alone allows the restrictions of the measures associated with the two adjacent cells to cancel.
Testing the cellwise inequalities against convex functions concentrating on the facet from the two opposite sides rules out such cancellation and
shows that both restricted measures vanish.
Consequently,
\[ 
\nu_i =d\sigma\big|_{\partial Q_i\cap\partial P}. 
\] 
Finally, a telescoping estimate for midpoint errors extends the convergence from smooth test functions to continuous convex functions.

%Organization
This paper is organized as follows. Section \ref{sec:Prelim} fixes the notation and recalls the required facts about secondary polytopes and GKZ vectors.
Section \ref{sec:Local} introduces local GKZ vectors, allocation weights, and the local lattice-discrepancy functional. 
Section \ref{sec:MainThm} states the external-boundary localization theorem (Theorem \ref{thm:main}).
Section \ref{sec:Proof} proves the theorem in four steps. We first replace the local lattice discrepancies by boundary-layer measures in Section \ref{sec:Step1}. 
Section \ref{sec:Step2} identifies the global limiting measure and retains the local convex inequalities. 
Next, in Section \ref{sec:Step3}, we show that the limiting measures vanish on internal facets. 
Finally, in Section \ref{sec:Step4}, we extend the convergence from smooth test functions to continuous convex functions.

%Sec2:
\section{Preliminaries}\label{sec:Prelim}
In this section, we first recall the optimal destabilizing function of a relatively K-unstable toric variety and the semistable decomposition determined by its maximal domains of affinity. We then fix the finite-dimensional notation used throughout the paper and review the required facts about marked polytopes, regular subdivisions, GKZ vectors, and secondary polytopes. 
Our conventions for secondary polytopes and GKZ vectors follow \cite[Chapter 7]{GKZ94} and \cite{LSY26, Yot16}.

%Sec2.1
\subsection{The optimal destabilizing function}\label{sec:Optimal}
Let \(M\cong\mathbb Z^n\) be a lattice, and write \( M_{\mathbb R}:=M\otimes_{\mathbb Z}\mathbb R.\)
Let \(P\) be an \(n\)-dimensional lattice polytope, equipped with Lebesgue measure \(dx\) and the boundary measure \(d\sigma\), normalized on each facet by its affine lattice. We briefly recall the optimal destabilizing function associated with \(P\) in the toric formulation of relative K-stability.

Let \(C(P)\) denote the space of continuous convex functions on \(P\), and let \(\operatorname{Aff}(P)\) be the space of affine functions on \(P.\) 
Let \(\ell_P\in \operatorname{Aff}(P)\) be the {\emph{extremal affine function}} determined by
\[
\int_Ph\, \ell_P\, dx=\int_{\partial P}h\,d\sigma \qquad\text{for every} \quad h\in  \operatorname{Aff}(P).
\]
Define the relative Donaldson-Futaki functional for the associated polarized toric variety \((X_P, L_P)\) by
\[
\mathcal L_P(\eta):=\int_{\partial P} \eta\, d\sigma-\int_P\eta\, \ell_P\,dx, \qquad \eta\in C(P).
\]
The polarized toric variety \((X_P,L_P)\) is called {\emph{relatively K-semistable with respect to toric degenerations}} if
\(\mathcal L_P(\eta)\geq 0\) for every rational piecewise-affine convex function \(\eta\) on \(P.\)
In this paper, we call \(P\) {\emph{relatively K-unstable}} if there exists a rational piecewise-affine convex function \(\eta\) on \(P\) such that \(\mathcal L_P(\eta)< 0.\)

Assume that \(P\) is relatively K-unstable. 
The normalized maximally destabilizing direction is represented by a concave function
\[
\Theta_P:P \longrightarrow \R
\]   
called the {\emph{optimal destabilizing function}}. 
We use the normalization for which
\begin{equation}\label{eq:Normalization}
\int_{\partial P}h\, d\sigma=\int_Ph\Theta_P\, dx, \qquad  h\in \operatorname{Aff}(P).
\end{equation}
Remark that we use the concave-density convention of \cite[\(\S\)4.1]{LSY26}, corresponding to Sz\'ekelyhidi's optimal convex destabilizer \cite{Sze08}.
Equivalently, the measure \(\Theta_P\, dx\) has the same total mass and first moments as \(d\sigma.\)

For \(\eta\in C(P)\), define
\[
\mathcal L_{\Theta_P}(\eta):=\int_{\partial P} \eta\,d\sigma-\int_P\eta\Theta_P\,dx.
\]
By \eqref{eq:Normalization}, \(\mathcal L_{\Theta_P}\) vanishes on affine functions. 
Hence it depends only on the class of \(\eta\) modulo \(\operatorname{Aff}(P)\), as required because adding an affine function corresponds to composing 
the associated toric degeneration with a product test configuration \cite{Don02}. 
The variational characterization of the optimal destabilizer implies
\begin{equation}\label{ineq:Optimal} 
\mathcal L_{\Theta_P}(\eta)\geq 0 \qquad \text{for every } \eta\in C(P);
\end{equation}
see \cite[\(\S\)3]{Sze08} and \cite[\(\S\)4]{LSY26}, with the latter written in the present concave-density normalization.
Thus \(\Theta_P\) records the maximally destabilizing contribution, and \eqref{ineq:Optimal} is the semistability inequality that remains after this contribution has been extracted.

Suppose that \(\Theta_P\) is piecewise affine, and let \(Q_1, \dots, Q_r\) be its maximal domains of affinity.
By Theorem \ref{thm:Gabor}, each \(Q_i\) satisfies
\begin{equation*}\label{ineq:ssDecomp}
\int_{\partial Q_i\cap \partial P}\eta\, d\sigma \geq \int_{Q_i}\eta\, \Theta_P\, dx
\end{equation*}
for every continuous convex function \(\eta\) on \(Q_i.\)
The important point for the present paper is that the left-hand side involves only the external boundary \(\partial Q_i\cap \partial P.\)
No boundary measure is assigned to an internal facet shared by two cells.

The finite-dimensional constructions below are designed to recover this picture.
For each positive integer \(k\), set 
\begin{equation}\label{def:Pk} 
P_k := P\cap (\Z/k)^n. 
\end{equation} 
The corresponding shortest GKZ vector \(\sigma_k\) (see Section \ref{sec:sGKZ}) determines a regular subdivision of \(P\), while its normalized convex envelope gives the piecewise-affine function
\begin{equation}\label{def:thetaPrelim}
\theta_k:=2k(1-Vk^n\sigma_k^\vee).
\end{equation}
For a Delzant polytope, \(\theta_k\) converges in the interior of \(P\) to \(\Theta_P\) by Theorem \ref{thm:LSY}.
The sGKZ subdivision should therefore be viewed as a finite-dimensional approximation to the decomposition of \(P\) into the maximal affine pieces of \(\Theta_P.\) 
The allocation weights introduced in Section \ref{sec:Local} give exact cellwise inequalities at each level \(k\), 
and Theorem \ref{thm:main} %the external-boundary localization theorem 
identifies their limits with the boundary terms in \eqref{ineq:ssDecomp}. 

In the following subsections, we introduce the finite-dimensional convex-geometric objects used to approximate \(\Theta_P\) and its canonical semistable decomposition. 

%Sec2.2
\subsection{Marked polytopes and regular subdivisions} 
For an \(n\)-dimensional lattice polytope \(P\subset M_{\mathbb R}\), let 
\[ 
A=\{\bs a_1,\ldots,\bs a_N\}\subset P, \qquad \bs a_i\in M
\] 
be a finite set such that 
\(
P=\conv(A). 
\) 
We refer to the pair \((P,A)\) as a \emph{marked polytope}. 
We use Euclidean volume normalized so that a fundamental parallelepiped of \(M\) has volume one, and write
\(
V:=\Vol(P). 
\) 
Following \cite[Definition~19]{LSY26}, a \emph{polyhedral subdivision} of \((P,A)\) is a finite collection
\[ 
\mathcal S=\{(Q_i,A_i)\}_{i\in I} 
\] 
of marked polytopes with \(A_i\subset A\cap Q_i\) and \(Q_i=\conv(A_i)\). The cells cover \(P\), include every face of each cell, and intersect along common faces whenever their intersection is nonempty. The marking on a face is the restriction of the marking on any cell containing it.
We usually identify \(\mathcal S\) with its collection of maximal cells and write 
\(
\mathcal S=\Set{Q_i | i\in I}. 
\) 
A subdivision is \emph{full} if \(\bigcup_i A_i=A\). In that case \(A_i=A\cap Q_i\) for each cell. A \emph{triangulation} is a subdivision whose maximal cells are \(n\)-simplices marked by their vertices. For a triangulation \(\mathcal T\) of \((P,A)\), we write
\(
\mathcal T\preceq(P,A). 
\) 
We do not require every point of \(A\) to be a vertex of a simplex unless this is explicitly stated. 
For \((P,A)\), we define an inner product space
\begin{equation}\label{eq:inner_prod}
\R^A:=\Set{f: A \longrightarrow \R}, \qquad \braket{f,g}:=\sum_{\bs a\in A}f(\bs a)g(\bs a).
\end{equation}
Let \(f\in\mathbb R^A\). Its {\emph{lower convex envelope}} is the function \(f^\vee:P\to\mathbb R\) defined by 
\begin{equation}\label{def:ConvexEnvelope} 
f^\vee(x) := \sup\Set{ \ell(x): \ell\in\operatorname{Aff}(P),\ \ell(\bs a)\leq f(\bs a) \text{ for every }\bs a\in A }.
\end{equation} 
%where \(\operatorname{Aff}(P)\) denotes the space of affine functions on \(P\).
Equivalently, \(f^\vee\) is the greatest convex function on \(P\) satisfying 
\[ 
f^\vee(\bs a)\leq f(\bs a) \qquad \text{for every }\bs a\in A. 
\] 
In particular, if \(g\) is convex on \(P\) and \(g(\bs a)\leq f(\bs a)\) for every \(\bs a\in A\), then 
\(g\leq f^\vee\) on \(P.\) 
The graph of \(f^\vee\) is the lower boundary of the convex hull of the lifted points 
\[ 
\{(\bs a,f(\bs a)):\bs a\in A\} \subset M_{\mathbb R}\times\mathbb R. 
\] 
Projecting the lower faces gives a subdivision \(\mathcal S(f)\) of \(P\). Its maximal cells are the maximal domains on which \(f^\vee\) is affine. A point of \(A\) marks a cell when its lift lies on the corresponding lower face. A subdivision obtained in this way is called \emph{regular} or \emph{coherent}.
A marked point \(\bs a\in A\) is called \emph{active} for \(f\) if 
\(
f^\vee(\bs a)=f(\bs a). 
\) 
For the sGKZ vectors used below, every marked point is active \cite[Theorems~37--38]{LSY26}. If \(\mathcal T\) and \(\mathcal S\) are subdivisions of \((P,A)\), we say that \(\mathcal T\) \emph{refines} \(\mathcal S\), and write
\(\mathcal T\preceq\mathcal S, \) 
if each marked cell of \(\mathcal T\) lies in a cell of \(\mathcal S\) and its marking is contained in that of the larger cell.

%Sec2.3
\subsection{GKZ vectors} 
Let \(\mathcal T\) be a triangulation of \((P,A)\). 
For \(\bs a\in A\), define the normalized GKZ coordinate of \(\mathcal T\) at \(\bs a\) by 
\begin{equation}\label{def:GlobalGKZ} 
g_{\mathcal T}(\bs a) := \frac{1}{(n+1)V} \sum_{\substack{\Delta\in\mathcal T\\ \bs a\in\operatorname{Vert}(\Delta)}} \Vol(\Delta),
\end{equation} 
where \(\Delta\) denotes a simplex in \(\mathcal T\).
The vector 
\[ 
g_{\mathcal T} = \bigl(g_{\mathcal T}(\bs a)\bigr)_{\bs a\in A} \in\mathbb R^A 
\] 
is called the \emph{normalized GKZ vector} associated with \(\mathcal T\). 
The normalization in \eqref{def:GlobalGKZ} gives 
\begin{equation}\label{eq:GKZMass} 
\sum_{\bs a\in A}g_{\mathcal T}(\bs a)=1. 
\end{equation} 
Indeed, every \(n\)-simplex has \(n+1\) vertices, and the simplices of \(\mathcal T\) cover \(P\) up to sets of measure zero. 
More generally, for every affine function \(h:P\to\mathbb R\), 
\begin{equation}\label{eq:GKZAffineMoment} 
\sum_{\bs a\in A} g_{\mathcal T}(\bs a)h(\bs a) = \frac1V\int_P h(x)\,dx. 
\end{equation} 
Indeed, the simplex integration formula \cite[(3.1)]{Yot16} gives
\begin{equation}\label{eq:SIF}
\frac{\Vol(\Delta)}{n+1} \sum_{\bs a\in\operatorname{Vert}(\Delta)}h(\bs a) =  \int_\Delta h(x)\,dx.
\end{equation}
Summing over the maximal simplices and using \eqref{def:GlobalGKZ} gives \eqref{eq:GKZAffineMoment}.
In particular, all normalized GKZ vectors lie in the affine subspace of \(\mathbb R^A\) determined by the mass condition \eqref{eq:GKZMass} and the first-moment conditions \eqref{eq:GKZAffineMoment}. See \cite[p. 222, $(1.8)$]{GKZ94}.
%Remark
\begin{rem}\label{rem:GKZNormalization} 
The unnormalized GKZ vector is often defined by 
\[ 
\phi_{\mathcal T}(\bs a) := \sum_{\substack{\Delta\in\mathcal T\\ \bs a\in\operatorname{Vert}(\Delta)}} \Vol(\Delta). 
\] 
Our convention is related to this one by \[ g_{\mathcal T} = \frac{1}{(n+1)V}\phi_{\mathcal T}. 
\] 
We use the normalized convention because it gives \(\sum_{\bs a\in A}g_{\mathcal T}(\bs a)=1\). 
\end{rem} 

The following standard inequality will be used repeatedly. 
For \(\eta\in\mathbb R^A\), let \(\eta^\vee\) denote its lower convex envelope. 
Then 
\begin{equation}\label{ineq:GKZConvex} 
\sum_{\bs a\in A}g_{\mathcal T}(\bs a)\eta(\bs a) \geq \frac1V\int_P\eta^\vee(x)\,dx. 
\end{equation} 
If \(\eta\) is convex on \(P\), its restriction to \(A\) satisfies \((\eta|_A)^\vee\geq\eta\) on \(P\) by \eqref{def:ConvexEnvelope}. Thus, as in \cite[Proposition~17]{LSY26},
\begin{equation}\label{ineq:GKZConvexFunction} 
\sum_{\bs a\in A}g_{\mathcal T}(\bs a)\eta(\bs a) \geq \frac1V\int_P\eta(x)\,dx. 
\end{equation} 
Equality holds in \eqref{ineq:GKZConvexFunction} whenever \(\eta\) is affine. 

%Sec2.4
\subsection{The secondary polytope} 
The \emph{normalized secondary polytope} of the marked polytope \((P,A)\) is 
\begin{equation}\label{def:SecondaryPolytope} 
\Sigma_{\mathrm{sec}}(A) := \conv\left\{ g_{\mathcal T}: \mathcal T \text{ is a triangulation of }(P,A) \right\} \subset\mathbb R^A. 
\end{equation} 
For the lattice configuration \(A=\{\bs a_1,\ldots , \bs a_N\}\subset\mathbb Z^n\), let
\[
X_A
=
\overline{
\left\{
[t^{\bs a_1}:\cdots:t^{\bs a_N}]
\mid t\in(\mathbb C^*)^n
\right\}}
\subset\mathbb P^{N-1}
\]
be the associated projective toric variety. Thus, \(X_A\) is the Zariski closure of the torus orbit of \([1:\cdots:1]\) under the monomial action determined by \(A.\)
For a projective toric variety associated with \(A\), the secondary polytope is, up to the standard affine normalization, its Chow polytope;
see \cite{KSZ92}, \cite[Chapter 8]{GKZ94}.

We also write \(\Sigma_{\mathrm{sec}}(P,A)\) when the ambient marked polytope needs to be emphasized. 
The vertices of \(\Sigma_{\mathrm{sec}}(A)\) are the GKZ vectors associated with regular triangulations \cite[p. 221, Theorem 1.7]{GKZ94}. 
More generally, faces correspond to regular subdivisions, with refinement corresponding to reverse inclusion of faces \cite[Chapter 7]{GKZ94}, \cite[Theorem~3.8]{Yot16}.
We denote by 
\[ 
F(\mathcal S)\subset\Sigma_{\mathrm{sec}}(A) 
\] 
the face corresponding to a regular subdivision \(\mathcal S\). 
It is the convex hull of the GKZ vectors associated with regular triangulations refining \(\mathcal S\): 
\begin{equation}\label{eq:FaceSubdivision} 
F(\mathcal S) = \conv\left\{ g_{\mathcal T}: \mathcal T\preceq\mathcal S \right\}. 
\end{equation} 
Consequently, if \(\sigma\in F(\mathcal S)\), then there exist triangulations \(\mathcal T_\alpha\preceq\mathcal S\) and coefficients \(\lambda_\alpha\geq0\) satisfying 
\begin{equation}\label{eq:FaceDecomposition} 
\sigma = \sum_\alpha\lambda_\alpha g_{\mathcal T_\alpha}, \qquad \sum_\alpha\lambda_\alpha=1. 
\end{equation} 
Such a decomposition need not be unique. In Section~\ref{sec:Local} we restrict its triangulations to the maximal cells of \(\mathcal S\).

For a triangulation \(\mathcal T\), let \(f_{\mathcal T}\) denote the piecewise-affine function 
whose restriction to each simplex of \(\mathcal T\) interpolates the values of \(f\) at its vertices. 
By the definition of \(g_\mathcal T(\bs a)\) in \eqref{def:GlobalGKZ}, it follows that
\begin{align}
\langle g_{\mathcal T},f\rangle
&=
\frac{1}{(n+1)V}
\sum_{\bs a\in A}
\sum_{\substack{\Delta\in\mathcal T\\ \bs a\in\operatorname{Vert}(\Delta)}}
\operatorname{Vol}(\Delta)f(\bs a)   \notag \\
&=
\frac{1}{V}
\sum_{\Delta\in\mathcal T}
\frac{\Vol(\Delta)}{n+1}
\sum_{\bs a\in\operatorname{Vert}(\Delta)}f(\bs a). \label{eq:InnerProd}
\end{align}
For each \(n\)-simplex \(\Delta\), let \(\restrict{f_{\mathcal T}}{{\Delta}}\) be the unique affine function 
taking the value \(f(\bs a)\) at each vertex \(\bs a\) of \(\Delta.\) 
Applying the simplex integration formula \eqref{eq:SIF} with \(h=\restrict{f_{\mathcal T}}{\Delta}\) gives
\[
\int_\Delta f_{\mathcal T}(x)\,dx
=
\frac{\operatorname{Vol}(\Delta)}{n+1}
\sum_{\bs a\in\operatorname{Vert}(\Delta)}f(\bs a).
\]
Substitution into \eqref{eq:InnerProd} yields
\begin{align*}
\langle g_{\mathcal T},f\rangle
&=
\frac{1}{V}\sum_{\Delta\in\mathcal T}
\int_\Delta f_{\mathcal T}(x)\,dx
=
\frac{1}{V}\int_P f_{\mathcal T}(x)\,dx.
\end{align*}
Since \(f_{\mathcal T}\ge f^\vee\), it follows that
\[
\langle g_{\mathcal T},f\rangle
\ge
\frac{1}{V}\int_Pf^\vee(x)\,dx.
\]
Equality holds precisely when \(f_{\mathcal T}=f^\vee\) on \(P,\) equivalently, when \(\mathcal T\) refines \(\mathcal S(f).\) 
Hence \(F(\mathcal S(f))\) is the face on which \(g\mapsto\langle g,f\rangle\) attains its minimum. See \cite[\S 7, Theorem~2.4]{GKZ94}.

%Sec2.5
\subsection{The shortest-GKZ vector}\label{sec:sGKZ} 
Use the Euclidean inner product on \(\mathbb R^A\) introduced in \eqref{eq:inner_prod}. The secondary polytope is compact and convex, so it contains a unique point of minimum norm.

%Def
\begin{defn}\label{def:ShortestGKZ} 
The \emph{shortest-GKZ vector} of \((P,A)\) is the unique vector 
\(
\sigma_A\in\Sigma_{\mathrm{sec}}(A) 
\) 
such that 
\[ 
\|\sigma_A\| = \min_{\sigma\in\Sigma_{\mathrm{sec}}(A)}\|\sigma\|. 
\] 
\end{defn} 
Equivalently, \(\sigma_A\) is the orthogonal projection of the origin onto \(\Sigma_{\mathrm{sec}}(A)\). 
It is therefore characterized by the variational inequality 
\begin{equation}\label{eq:ShortestVariational} 
\langle\sigma-\sigma_A,\sigma_A\rangle\geq0 \qquad \text{for every } \sigma\in\Sigma_{\mathrm{sec}}(A). 
\end{equation} 
Indeed, for \(\sigma\in\Sigma_{\mathrm{sec}}(A)\), the line segment 
\[ 
\sigma_A+t(\sigma-\sigma_A), \qquad 0\leq t\leq1, 
\] 
lies in \(\Sigma_{\mathrm{sec}}(A)\). 
Differentiating its squared norm at \(t=0\) gives \eqref{eq:ShortestVariational}. 
By \eqref{eq:ShortestVariational},  \(\sigma_A\) belongs to the face \(F(\mathcal S(\sigma_A))\) of \(\Sigma_{\mathrm{sec}}(A)\)
 on which the linear functional \(g\mapsto\langle g,\sigma_A\rangle\) attains its minimum.
We call the resulting regular subdivision
\[
\mathcal S(\sigma_A)=\{Q_1,\ldots,Q_r\}
\]
the \emph{shortest-GKZ subdivision}. If \(\mathcal S_A\) denotes the subdivision corresponding to the minimal face containing \(\sigma_A\), then \(\mathcal S_A\) refines \(\mathcal S(\sigma_A)\) \cite[Theorem~38(1)]{LSY26}.
By construction, \(\sigma_A^\vee\) is affine on every maximal cell \(Q_i\).
Because \(\sigma_A\) is a convex combination of GKZ vectors, \eqref{ineq:GKZConvexFunction} gives
\begin{equation}\label{ineq:ShortestGKZ} 
\sum_{\bs a\in A} \sigma_A(\bs a)\eta(\bs a) \geq \frac1V\int_P\eta(x)\,dx, 
\end{equation} 
for every continuous convex \(\eta\) on \(P\), with equality for affine functions. In Section~\ref{sec:Local} we derive its cellwise form.

%Sec2.6
\subsection{The quantized marked polytopes} 
We now specialize to the sequence of marked polytopes used in the remainder of the paper. 
Let \(P\subset\mathbb R^n\) be a fixed \(n\)-dimensional lattice polytope. 
For the quantized marking \(P_k\) defined in \eqref{def:Pk},
we regard \((P,P_k)\) as a marked polytope and denote its secondary polytope by 
\(
\Sigma_{\mathrm{sec}}(P_k). 
\) 
Let 
\(
\sigma_k\in\Sigma_{\mathrm{sec}}(P_k) 
\) 
be its shortest-GKZ vector, and let 
\(
\mathcal S(\sigma_k) = \{Q_{1,k},\ldots,Q_{r_k,k}\} 
\) 
be the associated regular subdivision. 
We set 
\[ 
A_{i,k}:=P_k\cap Q_{i,k}, \qquad V_{i,k}:=\Vol(Q_{i,k}), \qquad V:=\Vol(P). 
\] 
The convex envelope 
\(
\sigma_k^\vee:P\longrightarrow\mathbb R 
\) 
is affine on each \(Q_{i,k}\). 
Let \(\theta_k\) be the normalized piecewise-affine function defined in \eqref{def:thetaPrelim} that
is affine on every maximal cell of \(\mathcal S(\sigma_k)\). 
For a Delzant polytope, Theorem~\ref{thm:LSY} gives \(\theta_k(x)\to\Theta_P(x)\) at each interior point. We next study the contribution from each cell.

%Sec3
\section{Local GKZ vectors in the finite-dimensional setting}\label{sec:Local}
Write \(\sigma=\sigma_A\), let \((Q_i,A_i)\), \(1\le i\le r\), be the maximal cells of \(\mathcal S(\sigma)\), and set \(V=\Vol(P)\) and \(V_i=\Vol(Q_i)\). By \cite[Theorems~37--38]{LSY26}, this subdivision is full, all marked points are active, and \(\sigma(\bs a)>0\) for every \(\bs a\in A\).

%Sec3.1
\subsection{A weighted semistable decomposition}

%prop
\begin{prop}\label{prop:main}
There exist weights
\begin{equation}\label{def:weight}
w_i:A_i\longrightarrow[0,1],
\qquad
\sum_{i:\,\bs a\in A_i}w_i(\bs a)=1
\quad(\bs a\in A),
\end{equation}
such that, for every continuous convex function \(\eta\) on \(Q_i\),
\begin{equation}\label{ineq:Qi}
V\sum_{\bs a\in A_i}w_i(\bs a)\sigma(\bs a)\eta(\bs a)
\geq
\int_{Q_i}\eta(x)\,dx .
\end{equation}
Equality holds for every affine \(\eta\). Moreover, \(w_i(\bs a)>0\) at every vertex of \(Q_i\).
\end{prop}
%Proof
\begin{proof}
%Since \(\sigma\in F(\mathcal S(\sigma))\), equation~\eqref{eq:FaceDecomposition} gives triangulations \(\mathcal T_\alpha\) refining \(\mathcal S(\sigma)\) and coefficients \(\lambda_\alpha\) such that
By \eqref{eq:ShortestVariational}, \(\sigma\in F(\mathcal S(\sigma))\). Thus \eqref{eq:FaceDecomposition} gives triangulations
\(\mathcal T_\alpha\) refining \(\mathcal S(\sigma)\) and coefficients
\(\lambda_\alpha\) such that
\begin{equation}\label{eq:sGKZ_Bound}
\sigma=\sum_\alpha\lambda_\alpha g_{\mathcal T_\alpha},
\qquad
\lambda_\alpha\geq0,\qquad
\sum_\alpha\lambda_\alpha=1.
\end{equation}
For each \(i\), restrict \(\mathcal T_\alpha\) to the triangulation \(\mathcal T_{\alpha,i}:=\mathcal T_\alpha|_{Q_i}\) of \((Q_i,A_i)\). Its \emph{local GKZ vector} has coordinates
\[
g^{\,\mathrm{loc}}_{\mathcal T_{\alpha,i}}(\bs a) := \frac{1}{(n+1)V_i} \sum_{\substack{\Delta\in\mathcal T_{\alpha,i}\\ \bs a\in\operatorname{Vert}(\Delta)}} \operatorname{Vol}(\Delta), \qquad \bs a\in A_i. 
\]
Set \(\tau_i:=\sum_\alpha\lambda_\alpha g^{\,\mathrm{loc}}_{\mathcal T_{\alpha,i}}\in\Sigma_{\mathrm{sec}}(A_i)\).
Every maximal simplex of \(\mathcal T_\alpha\) belongs to exactly one maximal cell \(Q_i\). Grouping the simplices incident to \(\bs a\) by cell in \eqref{def:GlobalGKZ} gives
\[
g_{\mathcal T_\alpha}(\bs a)=\sum_{i:\,\bs a\in A_i}
\frac{V_i}{V}g^{\,\mathrm{loc}}_{\mathcal T_{\alpha,i}}(\bs a).
\]
Averaging with the coefficients \(\lambda_\alpha\) gives the local-to-global identity
\begin{equation}\label{eq:sGKZ_average}
\sigma(\bs a)=\sum_{i:\,\bs a\in A_i}\frac{V_i}{V}\tau_i(\bs a),
\qquad \bs a\in A.
\end{equation}
Define
\begin{equation}\label{def:wi}
w_i(\bs a):=\frac{V_i\tau_i(\bs a)}{V\sigma(\bs a)}.
\end{equation}
The denominator is positive, and each \(\tau_i\) has nonnegative coordinates. Dividing \eqref{eq:sGKZ_average} by \(\sigma(\bs a)\) therefore gives \eqref{def:weight}. Applying \eqref{ineq:GKZConvex} to the local triangulations and averaging gives
\begin{equation}\label{ineq:Tau}
\sum_{\bs a\in A_i}\tau_i(\bs a)\eta(\bs a)
\geq
\frac1{V_i}\int_{Q_i}
(\eta|_{A_i})^{\vee}\,dx
\geq
\frac1{V_i}\int_{Q_i}\eta(x)\,dx.
\end{equation}
Both inequalities are equalities when \(\eta\) is affine. Substituting \eqref{def:wi} proves \eqref{ineq:Qi}. Finally, each triangulation of \(Q_i\) uses every vertex of \(Q_i\). Its local GKZ vector is positive at each such vertex, hence \(\tau_i\) and \(w_i\) are positive there as well.
\end{proof}
The following example has a genuinely nontrivial sGKZ subdivision and explicitly illustrates the allocation at a shared wall.
%Ex
\begin{exa}[A two-cell weighted semistable decomposition]
Let \((P,A)\) be a marked polytope given by
\(P=[0,10]\) and \(A=\{0,4,5,6,10\}.\)
In this ordering, the normalized sGKZ vector is
\[
\sigma_A=\frac{1}{232}(49,45,44,45,49).
\]
Its convex envelope is
\[
\sigma_A^\vee(x)=\frac{44+|x-5|}{232},
\]
thus its canonical subdivision consists of
\( Q_1=[0,5]\) and \(Q_2=[5,10].\)
Indeed, we verify the minimality of \(\sigma_A\) as follows.
Consider the three triangulations of \((P, A)\) given by
\[
T_-=\bigl[ [0,4], [4,5], [5,10]\bigr],\qquad
T_+=\bigl[ [0,5], [5,6], [6,10]\bigr],\qquad
T_{\mathrm{full}}=\bigl[ [0,4], [4,5], [5,6], [6,10]\bigr].
\]
Direct calculation gives
\[
\sigma_A
=\frac{13}{58}g_{T_-}
+\frac{13}{58}g_{T_+}
+\frac{16}{29}g_{T_{\mathrm{full}}},
\]
hence \(\sigma_A\in\Sigma_{\mathrm{sec}}(A)\). For every \(g\in\Sigma_{\mathrm{sec}}(A)\), it follows that
\[
\langle g,\sigma_A\rangle
\geq \frac1{10}\int_0^{10}\sigma_A^\vee(x)\,dx
=\frac{93}{464}
=\|\sigma_A\|^2.
\]
This is the projection characterization of the least-norm point.

The corresponding local GKZ vectors are
\[
\tau_1=\frac1{116}(49,45,22),\qquad
\tau_2=\frac1{116}(22,45,49),
\]
indexed respectively by \(\{0,4,5\}\) and \(\{5,6,10\}\). Thus the allocation weights are
\begin{center}
\begin{tabular}{c|ccccc}
$a$          & ~$0$~ & ~$4$~ & ~$5$~ & ~$6$~ & ~$10$~\\  \hline
\(w_1(a)\) & ~$1$~ & ~$1$~ & ~$1/2$~ & ~$0$~ & ~$0$~ \\
\(w_2(a)\) & ~$0$~ & ~$0$~ & ~$1/2$~ & ~$1$~ & ~$1$~ 
\end{tabular}
\end{center}
Then \eqref{ineq:Qi} becomes the explicit inequality
\[
\frac5{116}\bigl(49\eta(0)+45\eta(4)+22\eta(5)\bigr)
\geq\int_0^5\eta(x)\,dx
\]
for every continuous convex \(\eta\) on \(Q_1\), with equality for affine functions. The second cell has the reflected inequality.
\end{exa}
The following proposition explains why relative instability forces nontrivial quantized subdivisions.
%Prop
\begin{prop}
Let \(P\) be a relatively \(K\)-unstable Delzant lattice polytope. Then
\(
\Theta_P\notin\operatorname{Aff}(P),
\)
and the shortest-GKZ subdivision of \(P\cap (\Z/k)^n\) has at least two maximal cells for every sufficiently large \(k\).
\end{prop}
%Proof
\begin{proof}
Let \(\ell_P\) be the extremal affine function, characterized by
\[
\int_P\ell_P h\,dx=\int_{\partial P}h\,d\sigma
\qquad\text{for every affine }h.
\]
The variational inequality for \(\Theta_P\) gives
\[
\int_{\partial P}f\,d\sigma-\int_P\Theta_Pf\,dx\geq0
\]
for convex tests, with equality for affine tests. Hence, if \(\Theta_P\) were affine, necessarily \(\Theta_P=\ell_P\), contradicting relative instability. 

On the other hand, Theorem~\ref{thm:LSY} gives
\[
\theta_k
=2k\bigl(1-\operatorname{Vol}(P)k^n\sigma_k^\vee\bigr)
\longrightarrow\Theta_P
\quad\text{in }L^2(P).
\]
If infinitely many subdivisions had only one maximal cell, the corresponding \(\theta_k\) would be affine. Since \(\operatorname{Aff}(P)\) is closed in 
\(L^2(P)\), their limit would be affine, a contradiction. 
\end{proof}

%Sec 3.2
\subsection{Interpretation as weighted relative Chow semistability}
We use a weighted version of the usual polyhedral criterion for torus-equivariant Chow semistability; compare \cite{Ono11, YZ19, LSY26}.

Equip \(\mathbb R^{A_i}\) with the weighted pairing
\[
\langle f,g\rangle_{w_i}
:=\sum_{\bs a\in A_i}w_i(\bs a)f(\bs a)g(\bs a),
\]
where $w_i(\bs a)$ is the weight defined in \eqref{def:wi}.
Define the affine function
\[
\ell_i^{\,w}:=\frac{V}{V_i}\sigma^\vee|_{Q_i}.
\]
%Prop
\begin{prop}
The function $\ell_i^{\,w}$ satisfies 
\begin{equation}\label{eq:RelChowSS}
\sum_{\bs a\in A_i}w_i(\bs a)\ell_i^{\,w}(\bs a)h(\bs a)
=\frac1{V_i}\int_{Q_i}h(x)\,dx
\end{equation}
for every affine function \(h:Q_i\to \R\). 
\end{prop}
\begin{proof}
Every marked point is active for \(\sigma\), so \(\ell_i^{\,w}(\bs a)=(V/V_i)\sigma(\bs a)\) for \(\bs a\in A_i\). By \eqref{def:wi},
\begin{equation}\label{Identity1}
w_i(\bs a)\ell_i^{\,w}(\bs a)=\tau_i(\bs a).
\end{equation}
The affine case of \eqref{ineq:Tau} now gives \eqref{eq:RelChowSS}.
\end{proof}

In view of \eqref{eq:RelChowSS}, define
\begin{equation}\label{def:relWtChow}
M_i^{\mathrm{rel},w}(f):=
\sum_{\bs a\in A_i}w_i(\bs a)\ell_i^{\,w}(\bs a)f(\bs a)
-\frac1{V_i}\int_{Q_i}f^{\vee}\,dx
\end{equation}
for every \(f\in\mathbb R^{A_i}\).
This gives a weighted toric analogue of relative Chow semistability; compare \cite{Ono11, YZ19},
\cite[Definition~27(2)]{LSY26}.
%Def
\begin{defn}\label{def:RCSS}
A marked cell \((Q_i,A_i)\) is \emph{relatively Chow semistable with respect to \(w_i\)} if \(M_i^{\mathrm{rel},w}(f)\geq0\) for every \(f\in\R^{A_i}\).
\end{defn}
Each cell, equipped with its allocation weights, is relatively Chow semistable in the sense of Definition \ref{def:RCSS}. 
Indeed, by \eqref{Identity1}, the weighted sum in \eqref{def:relWtChow} equals 
\(\sum_{\boldsymbol a\in A_i}\tau_i(\boldsymbol a)f(\boldsymbol a).\) 
Since \(\tau_i\) is a convex combination of local GKZ vectors, applying \eqref{ineq:GKZConvex} to each of these vectors gives
\[
\sum_{\boldsymbol a\in A_i}
\tau_i(\boldsymbol a)f(\boldsymbol a)
\geq
\frac{1}{V_i}\int_{Q_i}f^\vee\,dx.
\]
Therefore, \(\mathcal M_i^{\mathrm{rel},w_i}(f)\geq 0\) for every \(f\in\mathbb R^{A_i},\) as required.

%Sec3.3
\subsection{The quantized cellwise inequality}\label{sec:Quantized}
We now apply Proposition~\ref{prop:main} to \(A=P_k\) and the sGKZ subdivision \(\mathcal S(\sigma_k)=\{Q_{1,k},\ldots,Q_{r_k,k}\}\). As above, set \(A_{i,k}=P_k\cap Q_{i,k}\) and \(V_{i,k}=\Vol(Q_{i,k})\).
Choose a decomposition as in \eqref{eq:sGKZ_Bound},
\[
\sigma_k=\sum_{\alpha=1}^{N_k}\lambda_{\alpha,k}\,g_{\mathcal T_{\alpha,k}},  \qquad \lambda_{\alpha,k}\geq 0, \qquad \sum_{\alpha=1}^{N_k}\lambda_{\alpha,k}=1,
\]
where every \(\mathcal T_{\alpha,k}\) refines \(\mathcal S(\sigma_k)\). For \(\mathcal T_{\alpha,k}^{(i)}:=\mathcal T_{\alpha,k}|_{Q_{i,k}}\), the local GKZ coordinates are
\begin{equation}\label{def:QuantLocGKZ}
g_{\mathcal T_{\alpha,k}^{(i)}}^{\,\mathrm{loc}}(\bs a) := \frac{1}{(n+1)V_{i,k}} \sum_{\substack{\Delta\in \mathcal T_{\alpha,k}^{(i)}\\ \bs a\in\operatorname{Vert}(\Delta)}} \operatorname{Vol}(\Delta), \qquad \bs a\in A_{i,k}.
\end{equation}
Each local GKZ vector is nonnegative and has mass one. The same holds for the convex combination
\[
\tau_{i,k} := \sum_{\alpha=1}^{N_k} \lambda_{\alpha,k}\, g_{\mathcal T_{\alpha,k}^{(i)}}^{\,\mathrm{loc}}. 
\]
With \(A=P_k\), the local-to-global identity \eqref{eq:sGKZ_average} becomes
\begin{equation}\label{sig_tau} 
\sigma_k(\bs a) = \sum_{i:\,\bs a\in A_{i,k}} \frac{V_{i,k}}{V}\tau_{i,k}(\bs a), \qquad \bs a\in P_k. 
\end{equation} 
Since \(\sigma_k(\bs a)>0\) for all \(\bs a\in P_k\), the allocation weights are given by
\begin{equation}\label{def:AlloWt}
w_{i,k}(\bs a):=\frac{V_{i,k}\tau_{i,k}(\bs a)}{V\sigma_k(\bs a)}, \qquad \bs a\in A_{i,k}. 
\end{equation}
Dividing \eqref{sig_tau} by \(\sigma_k(\bs a)\) gives
\[
\sum_{i:\, \bs a\in A_{i,k}}w_{i,k}(\bs a)=1, \qquad 0\leq w_{i,k}(\bs a)\leq 1, \qquad (\bs a\in P_k). 
\]
%%%%%%%%%%%%%%%%%%%%%%%%% B_{i,k} argument
For every continuous convex function \(\eta\) on \(Q_{i,k}\), inequality~\eqref{ineq:Qi} becomes
\begin{equation}\label{ineq:Qi_k}
V\sum_{\bs a\in A_{i,k}} w_{i,k}(\bs a)\sigma_k(\bs a)\eta(\bs a) \geq \int_{Q_{i,k}}\eta(x)\,dx.
\end{equation}
%Def
\begin{defn}\label{def:LocalLattice}
Let \(A_{i,k}=P_k\cap Q_{i,k}\), let \(w_{i,k}\) be the weights in \eqref{def:AlloWt}, and recall from 
\eqref{def:thetaPrelim} that \(\theta_k=2k(1-Vk^n\sigma_k^\vee)\). The \emph{local lattice-discrepancy functional} is
\begin{equation*}
B_{i,k}(\eta):=
2k\left[
\frac1{k^n}
\sum_{\bs a\in A_{i,k}}w_{i,k}(\bs a)\eta(\bs a)
-\int_{Q_{i,k}}\eta(x)\,dx
\right].
\end{equation*}
\end{defn}
%Cor
\begin{cor}\label{cor:cellwise}
For every continuous convex function $\eta$ on $Q_{i,k}$, we have
\begin{equation}\label{ineq:Cellwise}
B_{i,k}(\eta)
-
\frac1{k^n}
\sum_{\bs a\in A_{i,k}}
w_{i,k}(\bs a)\theta_k(\bs a)\eta(\bs a)
\geq0,
\end{equation}
with equality whenever \(\eta\) is affine.
\end{cor}
\begin{proof}
At every marked point \(\bs a\), activity gives \(\sigma_k^\vee(\bs a)=\sigma_k(\bs a)\). Thus
\[
\frac{2k-\theta_k(\bs a)}{k^n}=2kV\sigma_k(\bs a).
\]
Substituting into the left-hand side of \eqref{ineq:Cellwise} gives
\[
2k\left[V\sum_{\bs a\in A_{i,k}}w_{i,k}(\bs a)\sigma_k(\bs a)\eta(\bs a)
-\int_{Q_{i,k}}\eta\,dx\right].
\]
The result, including equality for affine \(\eta\), now follows from Proposition~\ref{prop:main}.
\end{proof}
%%%%%%%%%%%%%%%%%%%%%%%%%%%%%%%%%%%%
%Equation \eqref{ineq:Cellwise} is an exact quantized analogue of the desired cellwise inequality. 

%Sec 4
\section{Statement of the main theorem}\label{sec:MainThm}
For a continuous convex function \(\eta\) on \(P\), the allocation identity and the global two-term lattice-sum formula \cite[Appendix~A, (A.1)]{LSY26} give
\begin{equation}\label{lim:B_{i,k}}
\sum_iB_{i,k}(\eta|_{Q_{i,k}})
=
2k\left[
\frac1{k^n}\sum_{\bs a\in P_k}\eta(\bs a)
-\int_P\eta\,dx
\right]
\longrightarrow
\int_{\partial P}\eta\,d\sigma
\end{equation}
for the sum of the local functionals. The following main result 
identifies the limit of each summand when the subdivisions converge without loss of dimension.

%Thm
\begin{thm}\label{thm:main}
Let \(P\) be an \(n\)-dimensional relatively K-unstable Delzant lattice polytope. Assume that, along the sequence under consideration,
\begin{itemize}
\item \(\sup_k\|\theta_k\|_{L^\infty(P)}<\infty\);
\item the subdivisions have a fixed finite number of maximal cells,
\(
\mathcal S(\sigma_k)=\{Q_{1,k},\ldots,Q_{r,k}\};
\)
\item \(Q_{i,k}\to Q_i\) in Hausdorff distance, where the \(Q_i\) are full-dimensional polytopes forming a face-to-face subdivision of \(P\).
\end{itemize}
Then
\begin{equation}\label{lim:B_{i,k}_ver2}
B_{i,k}(\eta)\longrightarrow
\int_{\partial Q_i\cap\partial P}\eta\,d\sigma
\end{equation}
for every fixed continuous convex \(\eta\) on \(P\), and also for every smooth test function defined near \(P\).
\end{thm}
The proof has four steps, carried out in Sections~\ref{sec:Step1}--\ref{sec:Step4}.

\begin{enumerate}[label=\emph{Step \arabic*.},ref=\arabic*,leftmargin=*]
%Step1
\item\label{step:replacement} \textbf{Replacement by boundary-layer measures.}
Spread each mass \(k^{-n}w_{i,k}(\bs a)\) uniformly over the cube centered at \(\bs a\), and let \(\rho_{i,k}\) be the resulting density.
The signed measure \(d\nu_{i,k}=2k(\rho_{i,k}-\mathbf1_{Q_{i,k}})\,dx\) is supported within distance \(O(k^{-1})\) of \(\partial Q_{i,k}\).
A uniform tubular-neighborhood estimate gives a bound on its total variation and ensures that every subsequential limit \(\nu_i\) 
is supported on \(\partial Q_i\) and gives zero mass to its codimension-two skeleton. 
For smooth \(\eta\), the centered-cube estimate gives
\[
B_{i,k}(\eta)=\int_{\R^n}\eta\,d\nu_{i,k}+O_\eta(k^{-1}).
\]
Thus, for smooth test functions, it remains to identify the limiting measures \(\nu_i.\)
%Step2
\item\label{step:global} \textbf{The global sum and the local inequalities.}
Summing over \(i\), the allocation identity and the two-term lattice-sum formula give \(\sum_i\nu_i=d\sigma\).
However, this identity determines only the sum of the limiting measures, not their individual contributions.
To obtain additional information, we use the cellwise convex inequalities from Corollary \ref{cor:cellwise}.
The discrete measures 
\[
\beta_{i,k}:=\frac{1}{k^{n}}\sum_{\bs a\in A_{i,k}}w_{i,k}(\bs a)\delta_{\bs a}
\] 
converge weakly to \(\mathbf1_{Q_i}\,dx\).
Together with \eqref{ineq:Cellwise} and the uniform bound \(C=\sup_k\|\theta_k\|_\infty\), this gives
\[
\int_{\partial Q_i}\eta\,d\nu_i\geq-C\int_{Q_i}\eta\,dx
\]
for every nonnegative smooth convex function \(\eta\).
This local inequality will be used to rule out cancellation of limiting measures on internal facets.
%Step3
\item\label{step:internal} \textbf{Vanishing on internal facets.}
Let \(F=Q_i\cap Q_j\) be an internal facet. 
Since \(d\sigma\) is supported on \(\partial P\), the global identity from Step \ref{step:global} implies \(\nu_i|_F+\nu_j|_F=0\).
This does not exclude the possibility that the two signed measures have nonzero contributions on \(F\)
that cancel each other. To exclude such cancellation,
choose affine coordinates \((z,s)\) with \(F\subset\{s=0\}\) and \(Q_i \subset \{s\geq0\} \). 
For a nonnegative smooth convex function \(h\) on the affine span of \(F\), 
consider 
\[
\eta_\varepsilon(z,s)=\max\left\{0,h(z)-\frac{s}{\varepsilon}\right\}.
\] 
As \(\varepsilon \downarrow 0\), these convex functions concentrate on \(F\) from the \(Q_i\)-side.
Applying the local inequality from Step \ref{step:global} and passing to the limit gives \(\int_F h\,d\nu_i\geq0\). 
The same argument from the  \(Q_j\)-side gives \(\int_F h\,d\nu_j\geq0\).
Since the two integrals sum to zero, both must vanish.
By expressing arbitrary smooth compactly supported test functions as
differences of nonnegative smooth convex functions, we conclude that
\(\restrict{\nu_i}{F}=\restrict{\nu_j}{F}=0.\)
Since the limiting measures give no mass to the codimension-two skeleton,
the global identity now yields  \(\nu_i=d\sigma|_{\partial Q_i\cap\partial P}\).
%Step4
\item\label{step:continuous} \textbf{Continuous convex tests.}
The centered-cube Taylor estimate used in Step \ref{step:replacement} requires smoothness and 
therefore cannot be applied directly to an arbitrary continuous convex function \(\eta.\) 
Instead, we compare the lattice value \(\eta(\bs a)\) with its average over the centered cube.
For cubes meeting the cell boundary, the error is controlled by the modulus of continuity 
of a continuous extension of \(\eta\). 
For cubes contained in \(P\), Jensen's inequality gives a nonnegative midpoint error. 
A telescoping estimate along lattice chains shows that the sum of these errors is \(o(k^{-1})\), 
and hence the same bound holds for the cubes contained in \(Q_{i,k}\).
Consequently, \(B_{i,k}(\eta)-\int\eta\,d\nu_{i,k}\to0\) for every continuous convex function \(\eta\) on \(P\).
Together with Step \ref{step:internal}, this completes the proof of Theorem \ref{thm:main}.
\end{enumerate}

%Sec 5
\section{Proof of Theorem \ref{thm:main}}\label{sec:Proof}
%Firstly, we replace the discrepancy by measures supported near the cell boundaries.
We begin by replacing the local lattice discrepancies with signed measures supported in shrinking neighborhoods of the cell boundaries.

%Sec5.1
\subsection{Step 1. Replacement of the discrepancy}\label{sec:Step1}

For \(\bs a\in (\Z/k)^n\), let
\[
C_k(\bs a):=\bs a+\left[-\frac{1}{2k},\frac{1}{2k}\right)^n
\]
be the half-open cube of side length \(k^{-1}\) centered at \(\bs a\). Extend the allocation weights in \eqref{def:AlloWt} by zero to the rescaled lattice, so that
\[
w_{i,k}(\bs a):=\begin{cases}
\dfrac{V_{i,k}\tau_{i,k}(\bs a)}{V\sigma_k(\bs a)}& \bs a\in A_{i,k},\\
\qquad 0 & \bs a\notin A_{i,k}.
\end{cases}
\]
Define the density \(\rho_{i,k}\) and the signed measure \(\nu_{i,k}\) by
\begin{equation*}
\rho_{i,k}(x)
:=
\sum_{\bs a\in (\Z/k)^n}
w_{i,k}(\bs a)\mathbf1_{C_k(\bs a)}(x), \qquad
d\nu_{i,k}
:=
2k\bigl(\rho_{i,k}-\mathbf1_{Q_{i,k}}\bigr)\,dx.
\end{equation*}

%Lem5.1
\begin{lem}\label{lem:Support}
For each \(i\) and \(k\),
\[
\operatorname{supp}\nu_{i,k}
\subset \left\{x:\operatorname{dist}(x,\partial Q_{i,k})\leq\frac{\sqrt n}{2k}\right\},
\qquad
\left|\frac{d\nu_{i,k}}{dx}\right|\leq 2k
\quad\text{a.e.}
\]
\end{lem}
\begin{proof}
Let \(x\in C_k(\bs a)\) and suppose that
\(\operatorname{dist}(x,\partial Q_{i,k})>\sqrt n/(2k)\).
Since \(|x-\bs a|\leq\sqrt n/(2k)\), the segment from \(x\) to \(\bs a\)
misses \(\partial Q_{i,k}\). If \(x\in Q_{i,k}\), then \(\bs a\) lies in the
interior of this cell. It belongs to no other maximal cell, so the allocation
identity gives \(w_{i,k}(\bs a)=1\). If \(x\notin Q_{i,k}\), then \(\bs a\)
is outside the cell as well and \(w_{i,k}(\bs a)=0\). In either case,
\(\rho_{i,k}(x)=\mathbf1_{Q_{i,k}}(x)\), proving the support inclusion.
The density bound follows from \(0\leq\rho_{i,k}\leq1\).
\end{proof}

We use the following geometric estimate to control the total variation of
\(\nu_{i,k}\) in a ball. Write
\(N_\delta(E)=\{y:\operatorname{dist}(y,E)\leq\delta\}\).

%Lem5.2
\begin{lem}[Uniform boundary parametrization]\label{lem:UniformBoundary}
Suppose that a family of compact convex sets \(K_\alpha\subset\mathbb R^n\)
satisfies
\[
B(p_\alpha,r_0)\subset K_\alpha\subset B(p_\alpha,R_0)
\]
for some \(p_\alpha\in K_\alpha\) and constants \(0<r_0\leq R_0<\infty\)
independent of \(\alpha\). The radial maps
\(\Phi_\alpha:S^{n-1}\to\partial K_\alpha\) centered at \(p_\alpha\)
are uniformly bi-Lipschitz. Moreover, for \(x\in\mathbb R^n\), \(t>0\),
and \(0<\delta\leq r_0/4\),
\begin{equation}\label{eq:UniformTubularConvex}
\mathcal L^n\bigl(B(x,t)\cap N_\delta(\partial K_\alpha)\bigr)
\leq C\delta(t+\delta)^{n-1},
\end{equation}
where \(C\) depends only on \(n,r_0,R_0\).
\end{lem}
\begin{proof}
Translating each \(K_\alpha\), we may assume that \(p_\alpha=0\). Let \(\gamma_\alpha\) be
its Minkowski functional. The inclusions \(B(0,r_0)\subset K_\alpha\subset B(0,R_0)\) imply
%Subadditivity and the inner ball bound give
\[
|\gamma_\alpha(x)-\gamma_\alpha(y)|\leq r_0^{-1}|x-y|.
\]
Hence the radial function \(\rho_\alpha=1/\gamma_\alpha\) on \(S^{n-1}\) satisfies
%On \(S^{n-1}\) the radial function \(\rho_\alpha=1/\gamma_\alpha\)
%takes values in \([r_0,R_0]\), and hence
\[
r_0\leq \rho_\alpha\leq R_0, \quad
|\rho_\alpha(u)-\rho_\alpha(v)|\leq \frac{R_0^2}{r_0}|u-v|.
\]
Consequently, the radial parametrization \(\Phi_\alpha(u)=\rho_\alpha(u)u\) has Lipschitz constant
at most \(R_0+R_0^2/r_0\). Its inverse is the radial projection
\(y\mapsto y/|y|\), whose Lipschitz constant on \(\partial K_\alpha\) is at most \(2/r_0.\)
Thus the parameterizations are uniformly bi-Lipschitz.

To prove \eqref{eq:UniformTubularConvex}, set
\(E=\partial K_\alpha\cap{B}(x,t+\delta)\).
Every point of \(B(x,t)\cap N_\delta(\partial K_\alpha)\) lies within
distance \(\delta\) of \(E\). 
If \(E\) is nonempty, choose \(y_0\in E\) and set \(u_0=\Phi_\alpha^{-1}(y_0)\). 
Since \(E\subset B(x,t+\delta)\), the inverse Lipschitz bound gives
\[
|\Phi_\alpha^{-1}(y)-u_0|\leq C(t+\delta)
\qquad (y\in E).
\]
Thus \(\Phi_\alpha^{-1}(E)\) is contained in a spherical cap of radius at most \(C(t+\delta)\), 
where \(C\) depends only on \(r_0\) and \(R_0\). 
Since \(S^{n-1}\) is a compact smooth manifold of dimension \(n-1\), 
a spherical cap of radius \(R\) can be covered by at most \(C(1+R/\delta)^{n-1}\) spherical caps of radius \(\delta\),
with a constant depending only on \(n.\)
Applying this estimate with \(R=C(t+\delta)\), and using \(t+\delta\geq \delta\),
we obtain a covering of \(\Phi_\alpha^{-1}(E)\) by at most \(C((t+\delta)/\delta)^{n-1}\) spherical caps of radius \(\delta\).

Since \(\Phi_\alpha\) is uniformly Lipschitz, the images of these caps are contained in Euclidean balls of radius \(C\delta\).
These balls cover \(E.\)
Every point of \(B(x,t)\cap N_\delta(\partial K_\alpha)\) lies within distance \(\delta\) of \(E\).
Hence, enlarging the covering balls by \(\delta\),
we obtain a covering of  \(B(x,t)\cap N_\delta(\partial K_\alpha)\) by the same number of Euclidean balls of radius \(C\delta\).

Summing their volumes gives
\[
\mathcal L^n\bigl(B(x,t)\cap N_\delta(\partial K_\alpha)\bigr)\leq C\left(\frac{t+\delta}{\delta}\right)^{n-1}\delta^n
= C\delta(t+\delta)^{n-1},
\]
as required.
%cover \(E\) by balls of diameter at most \(C\delta\), where \(C\) depends only on \(n,r_0, R_0\).
%Enlarging these balls by \(\delta\) and summing their volumes yields \eqref{eq:UniformTubularConvex}.
\end{proof}
%Lem5.3
\begin{lem}\label{lem:TubNbhd}
There is a constant \(C\), independent of \(i,k,x,t\), such that for every
\(x\in\mathbb R^n\) and \(t>0\),
\begin{equation}\label{TublarEstim}
\|\nu_{i,k}\|(B(x,t))\leq C\left(t+\frac{1}{2k}\right)^{n-1}.
\end{equation}
\end{lem}
\begin{proof}
Each Hausdorff limit \(Q_i\) contains a ball \(B(p_i,2r_i)\) with \(r_i>0\). Hausdorff convergence of compact convex sets is equivalent to uniform
convergence of their support functions on \(S^{n-1}\). % see, for example, \cite{Sch14}. 
Indeed, writing \(h_K\) for the support function of a compact convex set \(K\), the inclusion
\(B(p_i,2r_i)\subset Q_i\) gives 
\[
h_{Q_i}(u)\geq\langle p_i,u \rangle +2r_i\qquad (u\in S^{n-1}).
\]
By uniform convergence of the support functions, for all sufficiently large \(k\),
\[
h_{Q_{i,k}}(u)\geq\langle p_i,u \rangle +r_i=h_{B(p_i, r_i)}(u).
\]
The characterization of inclusion by support functions therefore yields
\(B(p_i,r_i)\subset Q_{i,k}\) for all sufficiently large \(k\). See \cite{Sch14} for more details.
There are finitely many cells, so we can use the same inner radius
\(r_0=\min_i r_i>0\) for all of them. Since \(Q_{i,k}\subset P\),
we can also use the same outer radius \(R_0>\operatorname{diam}(P)\).
Thus Lemma \ref{lem:UniformBoundary} applies uniformly to the family \(\{Q_{i,k}\}.\)

Set \(\delta_k=\sqrt n/(2k)\). For \(k\) large enough that
\(\delta_k\leq r_0/4\), Lemmas~\ref{lem:Support} and~\ref{lem:UniformBoundary} give
\begin{align*}
\|\nu_{i,k}\|(B(x,t))
&\leq 2k\,\mathcal L^n\bigl(B(x,t)\cap N_{\delta_k}(\partial Q_{i,k})\bigr)\\
&\leq 2kC\delta_k(t+\delta_k)^{n-1}
\leq C'\left(t+\frac{1}{2k}\right)^{n-1}.
\end{align*}
For the finitely many remaining levels, each \(Q_{i,k}\) is a full-dimensional compact polytope,
so the same argument applies with constants depending on \(i\) and \(k\).
Taking the maximum over these finitely many constants and enlarging \(C'\) proves \eqref{TublarEstim} for all \(k\).
%Enlarging \(C'\) to cover the finitely many remaining measures gives
%\eqref{TublarEstim} for all \(k\).
\end{proof}

%Prop5.4
\begin{prop}\label{prop:Taylor}
For each \(\eta\) of class \(C^2\) on a neighborhood of \(P\),
\begin{equation}\label{B_{i,k}}
B_{i,k}(\eta)=\int_{\R^n}\eta\,d\nu_{i,k}+O_\eta(k^{-1}).
\end{equation}
\end{prop}
\begin{proof}
By the definitions of \(B_{i,k}\) and \(\nu_{i,k}\),
\[
\int_{\R^n}\eta\,d\nu_{i,k}-B_{i,k}(\eta)
=2k\sum_{\bs a\in A_{i,k}}w_{i,k}(\bs a)
\left(\int_{C_k(\bs a)}\eta(x)\,dx-\frac{\eta(\bs a)}{k^n}\right).
\]
For large \(k\) all cubes centered in \(P_k\) lie in a fixed compact
neighborhood of \(P\) on which \(D^2\eta\) is bounded.
Taylor expansion at \(\bs a\) gives
\(\eta(\bs a+u)=\eta(\bs a)+\nabla\eta(\bs a)\cdot u+O_\eta(|u|^2)\).
The linear term integrates to zero on the centered cube. Since the cube
has volume \(k^{-n}\) and \(|u|\leq\sqrt n/(2k)\), we obtain
\begin{equation}\label{eq:Cube}
\int_{C_k(\bs a)}\eta(x)\,dx
=\frac{\eta(\bs a)}{k^n}+O_\eta(k^{-n-2})
\end{equation}
uniformly in \(\bs a\in P_k\). 
Since \(0\leq w_{i,k}(\bs a)\leq 1\) and \(\#P_k=O(k^n)\), summing \eqref{eq:Cube} over \(\bs a\in A_{i,k}\) gives
\begin{align*}
\left|
\int_{\mathbb R^n}\eta\,d\nu_{i,k}
-B_{i,k}(\eta)
\right|
&\leq C_\eta k
\sum_{\bs a\in A_{i,k}}
w_{i,k}(\bs a)k^{-n-2}\\
&\leq C_\eta k^{-n-1}\#P_k=O_\eta(k^{-1}).
\end{align*}
This proves \eqref{B_{i,k}}.
%The weights are at most one, and
%\(\#P_k=O(k^n)\). Summing \eqref{eq:Cube} with these weights and
%multiplying by \(2k\) proves \eqref{B_{i,k}}.
\end{proof}

%Lem 5.5
\begin{lem}[Limits of the boundary measures]\label{lem:BoundaryLimits}
Every sequence of levels tending to infinity has a subsequence along which, simultaneously for \(i=1,\ldots,r\),
\begin{equation}\label{convergence}
\nu_{i,k}\stackrel{*}{\rightharpoonup}\nu_i,
\qquad
\operatorname{supp}\nu_i\subset\partial Q_i,
\end{equation}
for finite signed Radon measures \(\nu_i\) on \(\R^n\). The limits satisfy
\begin{equation}\label{UnifEstim}
\|\nu_i\|(B(x,t))\leq Ct^{n-1}
\end{equation}
for all \(x\in\R^n\) and \(t>0\), with \(C\) independent of \(i\). In particular,
\begin{equation}\label{NoCodim2}
\nu_i\ll\mathcal H^{n-1}\big|_{\partial Q_i}.
\end{equation}
\end{lem}
\begin{proof}
We divide the proof into four steps.

\smallskip
\noindent
\textit{Step I. Extraction of weakly convergent subsequences.}
By Lemma~\ref{lem:Support}, all the measures \(\nu_{i,k}\) are supported in a fixed compact neighborhood \(K\) of \(P\).
Applying \eqref{TublarEstim} to a ball containing \(K\) gives
\[
\sup_{i,k}\|\nu_{i,k}\|(\mathbb R^n)<\infty.
\]
Since \(C(K)\) is separable, weak-* compactness in \(C(K)^*\) yields a weakly convergent subsequence for each fixed \(i\).
As there are only finitely many cells, a successive
subsequence extraction gives a common subsequence along which
\[
\nu_{i,k}\overset{*}{\rightharpoonup}\nu_i,
\qquad i=1,\ldots,r,
\]
for finite signed Radon measures $\nu_i$.

\smallskip
\noindent
\textit{Step I\hspace{-0.1em}I. Localization of the supports.}
We next show that
\(\operatorname{supp}\nu_i\subset\partial Q_i.\)
By Lemma~\ref{lem:Support},
\[
\operatorname{supp}\nu_{i,k}
\subset N_{\delta_k}(\partial Q_{i,k}),
\qquad
\delta_k=\frac{\sqrt n}{2k}\longrightarrow0.
\]
We claim that every accumulation point of a sequence
\(y_k\in\partial Q_{i,k}\) belongs to \(\partial Q_i\).

Indeed, after passing to a subsequence, suppose
\(y_k\to y\).
Choose a unit supporting normal \(u_k\) to \(Q_{i,k}\)
at \(y_k\).
Passing to a further subsequence, we may assume
\(u_k\to u\in S^{n-1}\).
Since
\[
\langle u_k,y_k\rangle=h_{Q_{i,k}}(u_k),
\]
the uniform convergence of support functions gives
\[
\langle u,y\rangle=h_{Q_i}(u).
\]
Moreover, \(y\in Q_i\) by Hausdorff convergence.
Thus \(y\) lies on a supporting hyperplane of \(Q_i\),
and hence \(y\in\partial Q_i\).

It follows that every compact subset of
$\R^n\setminus\partial Q_i$ is eventually
disjoint from $\operatorname{supp}\nu_{i,k}$.
Consequently, for every
$\varphi\in C_c(\mathbb R^n\setminus\partial Q_i)$,
\[
\int_{\mathbb R^n}\varphi\,d\nu_i
=
\lim_{k\to\infty}
\int_{\mathbb R^n}\varphi\,d\nu_{i,k}
=0.
\]
This proves
$\operatorname{supp}\nu_i\subset\partial Q_i$.

\smallskip
\noindent
\textit{Step I\hspace{-0.1em}I\hspace{-0.1em}I. Growth estimate for the limiting measures.}
For every open ball $B(x,t)$, lower semicontinuity
of total variation under weak-* convergence gives
\[
\|\nu_i\|(B(x,t))
\leq
\liminf_{k\to\infty}
\|\nu_{i,k}\|(B(x,t)).
\]
Combining this with \eqref{TublarEstim}, we obtain
\[
\begin{aligned}
\|\nu_i\|(B(x,t))
&\leq
\liminf_{k\to\infty}
C\left(t+\frac{1}{2k}\right)^{n-1}=Ct^{n-1}.
\end{aligned}
\]
This proves \eqref{UnifEstim}.

\smallskip
\noindent
\textit{Step I\hspace{-0.1em}V. Absolute continuity and the
codimension-two skeleton.}
Let $E\subset\partial Q_i$ be a Borel set with
$\mathcal H^{n-1}(E)=0$.
By the definition of Hausdorff measure, for every
$\varepsilon>0$ there exists a countable covering
\[
E\subset\bigcup_{j=1}^{\infty}B(x_j,r_j)\qquad
\text{such that}\qquad
\sum_{j=1}^{\infty}r_j^{n-1}<\varepsilon.
\]
Using countable subadditivity of total variation
and  \eqref{UnifEstim}, we obtain
\[
\begin{aligned}
\|\nu_i\|(E)
&\leq
\sum_{j=1}^{\infty}
\|\nu_i\|(B(x_j,r_j))
\leq
C\sum_{j=1}^{\infty}r_j^{n-1}
<C\varepsilon.
\end{aligned}
\]
Since $\varepsilon>0$ is arbitrary,
$\|\nu_i\|(E)=0$.
Together with the support inclusion established
in Step I\hspace{-0.1em}I, this proves
\[
\nu_i\ll
\mathcal H^{n-1}\big|_{\partial Q_i}.
\]

Finally, the codimension-two skeleton of $Q_i$
is a finite union of faces of dimension at most
$n-2$, and therefore has zero
$\mathcal H^{n-1}$-measure.
By \eqref{NoCodim2}, it carries no mass of $\nu_i$.
\end{proof}

%Sec5.2
\subsection{Step 2. The global sum and the local convex inequalities}\label{sec:Step2}

%Lem5.6
\begin{lem}
Along the common subsequence of Lemma~\ref{lem:BoundaryLimits}, the limiting measures satisfy
\begin{equation}\label{GlobBdMes}
\sum_{i=1}^r d\nu_i=d\sigma,
\end{equation}
where \(d\sigma\) is viewed as a measure on \(\R^n\) supported on \(\partial P\).
\end{lem}
\begin{proof}
Since \(\sum_i w_{i,k}(\bs a)=\mathbf 1_{P_k}(\bs a)\) at every lattice point, the definition of \(\rho_{i,k}\) gives
\[
\sum_{i=1}^r\rho_{i,k}=\sum_{\bs a\in P_k}\mathbf 1_{C_k(\bs a)}.
\]
The cells \(Q_{i,k}\) cover \(P\) and have disjoint interiors. Their boundaries have Lebesgue measure zero, so \(\sum_i\mathbf 1_{Q_{i,k}}=\mathbf 1_P\) almost everywhere. Hence
\begin{equation}\label{eq:A}
\sum_{i=1}^r d\nu_{i,k}
=2k\left(\sum_{\bs a\in P_k}\mathbf 1_{C_k(\bs a)}-\mathbf 1_P\right)dx.
\end{equation}

Let \(\varphi\in C_c^\infty(\R^n)\). By the centered-cube estimate \eqref{eq:Cube},
\[
\int_{C_k(\bs a)}\varphi(x)\,dx
=\frac{\varphi(\bs a)}{k^n}+O_\varphi(k^{-n-2})
\]
uniformly in \(\bs a\in P_k\). Since \(\#P_k=O(k^n)\), testing \eqref{eq:A} against \(\varphi\) yields
\[
\sum_{i=1}^r\int_{\R^n}\varphi\,d\nu_{i,k}
=2k\left[\frac{1}{k^n}\sum_{\bs a\in P_k}\varphi(\bs a)-\int_P\varphi\,dx\right]
+O_\varphi(k^{-1}).
\]
By the two-term Euler--Maclaurin formula for
smooth functions on a lattice polytope, we have
\[
2k\left[
\frac{1}{k^n}\sum_{a\in P_k}\varphi(a)
-\int_P\varphi\,dx
\right]
\longrightarrow
\int_{\partial P}\varphi\,d\sigma.
\]
Since the error term above is $O_\varphi(k^{-1})$,
we conclude that
\[
\lim_{k\to\infty}
\sum_{i=1}^r\int_{\mathbb R^n}
\varphi\,d\nu_{i,k}
=
\int_{\partial P}\varphi\,d\sigma.
\]
On the other hand, along the common subsequence
of Lemma~\ref{lem:BoundaryLimits}, we have
\(\nu_{i,k}\rightharpoonup\nu_i\) for every
\(i=1,\ldots,r\).
Since the number of cells is fixed and finite,
\begin{align*}
\lim_{k\to\infty}
\sum_{i=1}^r
\int_{\mathbb R^n}\varphi\,d\nu_{i,k}
&=
\sum_{i=1}^r
\int_{\mathbb R^n}\varphi\,d\nu_i
=
\int_{\mathbb R^n}
\varphi\,d\left(\sum_{i=1}^r\nu_i\right).
\end{align*}
Consequently,
\[
\int_{\mathbb R^n}
\varphi\,d\left(\sum_{i=1}^r\nu_i\right)
=
\int_{\partial P}\varphi\,d\sigma
\]
for every $\varphi\in C_c^\infty(\mathbb R^n)$.
Since smooth compactly supported functions
determine finite signed Radon measures,
we obtain \eqref{GlobBdMes}.
\end{proof}
 
The global identity \eqref{GlobBdMes} determines only the sum of the limiting measures. 
In particular, it does not imply that each \(\nu_i\) is supported
on the external boundary \(\partial Q_i\cap\partial P\).
Indeed, on an internal facet shared by two adjacent cells, the corresponding signed measures may have nonzero contributions
that cancel in the global sum.
To rule out this possibility, we need additional
information about each individual measure.
We obtain such information by passing the
cellwise convex inequalities of Corollary~\ref{cor:cellwise}
to the limit.
Define
\[
\beta_{i,k}:=\frac{1}{k^n}\sum_{\bs a\in (\Z/k)^n}w_{i,k}(\bs a)\delta_{\bs a}.
\]

%Lem 5.7
\begin{lem}\label{lem:beta_{i,k}}
The measures \(\beta_{i,k}\) converge weakly to \(\mathbf1_{Q_i}\,dx\). Thus, for every \(\varphi\in C_c(\R^n)\),
\begin{equation}\label{eq:beta_{i,k}}
\int_{\R^n}\varphi\,d\beta_{i,k}\longrightarrow\int_{Q_i}\varphi\,dx.
\end{equation}
\end{lem}
\begin{proof}
Write
\[
\omega_\varphi(t)
:=
\sup_{\substack{x,y\in\mathbb R^n\\|x-y|\leq t}}
|\varphi(x)-\varphi(y)|,
\]
and set \(\delta_k=\sqrt n/(2k)\).
Since \(\varphi\in C_c(\mathbb R^n)\), it is uniformly continuous, and hence
\[
\omega_\varphi(t)\longrightarrow 0
\qquad (t\downarrow0).
\]
Every point of \(C_k(\bs a)\) lies within \(\delta_k\) of \(\bs a\). Comparing the value at the center with the integral over the cube gives
\begin{align*}
\left|\int_{\R^n}\varphi\,d\beta_{i,k}-\int_{\R^n}\varphi\rho_{i,k}\,dx\right|
&\leq \sum_{\bs a\in A_{i,k}}w_{i,k}(\bs a)
\int_{C_k(\bs a)}|\varphi(\bs a)-\varphi(x)|\,dx\\
&\leq \omega_\varphi(\delta_k)\,k^{-n}\sum_{\bs a\in A_{i,k}}w_{i,k}(\bs a).
\end{align*}
The last sum is \(O(k^n)\), since \(w_{i,k}\leq1\) and \(\#P_k=O(k^n)\), so the difference tends to zero.

We next compare \(\rho_{i,k}\) with the indicator
function of \(Q_{i,k}\).
By Lemma~\ref{lem:Support},
\[
\operatorname{supp}
\bigl(\rho_{i,k}-\mathbf 1_{Q_{i,k}}\bigr)
\subset
N_{\delta_k}(\partial Q_{i,k}),
\qquad
\delta_k=\frac{\sqrt n}{2k}.
\]
Moreover, since
$0\leq\rho_{i,k}\leq 1$, we have
\[
\left|
\rho_{i,k}-\mathbf 1_{Q_{i,k}}
\right|\leq 1
\quad\text{a.e.}
\]
Consequently,
\[
\begin{aligned}
\left|
\int_{\mathbb R^n}\varphi\rho_{i,k}\,dx
-\int_{Q_{i,k}}\varphi\,dx
\right|
&\leq
\|\varphi\|_\infty
\int_{\mathbb R^n}
\left|
\rho_{i,k}-\mathbf 1_{Q_{i,k}}
\right|dx\\
&\leq
\|\varphi\|_\infty
\mathcal L^n
\bigl(N_{\delta_k}(\partial Q_{i,k})\bigr).
\end{aligned}
\]
Since all the cells \(Q_{i,k}\) are contained in
the fixed compact polytope \(P\), we may choose
a ball \(B(x_0,R)\) containing
\(N_{\delta_k}(\partial Q_{i,k})\)
for all sufficiently large \(k\).
Applying \eqref{eq:UniformTubularConvex} with this fixed ball gives
\[
\mathcal L^n
\bigl(N_{\delta_k}(\partial Q_{i,k})\bigr)
\leq
C\delta_k(R+\delta_k)^{n-1}
=O(k^{-1}).
\]
Therefore,
\[
\left|
\int_{\mathbb R^n}\varphi\rho_{i,k}\,dx
-\int_{Q_{i,k}}\varphi\,dx
\right|
=O_\varphi(k^{-1}).
\]

Finally, Hausdorff convergence of the convex cells to the full-dimensional polytope \(Q_i\) gives \(\mathcal L^n(Q_{i,k}\triangle Q_i)\to0;\) see \cite{Sch14}. Hence
\[
\left|\int_{Q_{i,k}}\varphi\,dx-\int_{Q_i}\varphi\,dx\right|
\leq \|\varphi\|_\infty\,\mathcal L^n(Q_{i,k}\triangle Q_i)\longrightarrow0.
\]
Combining the three estimates proves \eqref{eq:beta_{i,k}}.
\end{proof}

%Prop 5.8
\begin{prop}
Let \(C=\sup_k\|\theta_k\|_{L^\infty(P)}\). For every nonnegative smooth convex function \(\eta\) defined near \(P\),
\begin{equation}\label{ineq:LocConv}
\int_{\partial Q_i}\eta\,d\nu_i\geq-C\int_{Q_i}\eta\,dx.
\end{equation}
\end{prop}
\begin{proof}
Recall from Corollary~\ref{cor:cellwise} that, for every nonnegative smooth convex function \(\eta\),
\[
B_{i,k}(\eta)
\geq
\frac{1}{k^n}
\sum_{\bs a\in A_{i,k}}
w_{i,k}(\bs a)\theta_k(\bs a)\eta(\bs a).
\]
By the definition of \(\beta_{i,k}\), this becomes
\[
B_{i,k}(\eta)
\geq
\int_{\mathbb R^n}
\theta_k\eta\,d\beta_{i,k}.
\]
Set
\(
C:=\sup_k\|\theta_k\|_{L^\infty(P)}<\infty.
\)
Since $\theta_k\geq -C$ on $P$,
$\eta\geq0$, and $\beta_{i,k}$ is a positive
measure, we obtain
\[
\int_{\mathbb R^n}
\theta_k\eta\,d\beta_{i,k}
\geq
-C\int_{\mathbb R^n}
\eta\,d\beta_{i,k}.
\]
Consequently,
\[
B_{i,k}(\eta)
\geq
-C\int_{\mathbb R^n}
\eta\,d\beta_{i,k}.
\]

We now pass to the limit along the common
subsequence of Lemma~\ref{lem:BoundaryLimits}.
First, Proposition~\ref{prop:Taylor} gives
\[
B_{i,k}(\eta)
=
\int_{\mathbb R^n}\eta\,d\nu_{i,k}
+O_\eta(k^{-1}).
\]
Since $\nu_{i,k}\rightharpoonup\nu_i$
and the measures are supported in a fixed
compact neighborhood of $P$, we obtain
\[
\lim_{k\to\infty}B_{i,k}(\eta)
=
\int_{\mathbb R^n}\eta\,d\nu_i.
\]
Here, if necessary, we multiply $\eta$ by a
smooth compactly supported cutoff function
equal to one on that neighborhood.
By Lemma~\ref{lem:BoundaryLimits},
$\operatorname{supp}\nu_i\subset\partial Q_i$.
Hence
\[
\int_{\mathbb R^n}\eta\,d\nu_i
=
\int_{\partial Q_i}\eta\,d\nu_i.
\]

On the other hand, Lemma~\ref{lem:beta_{i,k}} gives
\[
\lim_{k\to\infty}
\int_{\mathbb R^n}\eta\,d\beta_{i,k}
=
\int_{Q_i}\eta\,dx.
\]
Again, the weak convergence may be tested using a compactly supported cutoff equal to one near \(P\).
Passing to the limit in the finite-dimensional inequality therefore yields \eqref{ineq:LocConv} as required.
\end{proof}

%Sec5.3
\subsection{Step 3. Vanishing of internal-wall measures}\label{sec:Step3}

Let \(F=Q_i\cap Q_j\) be an internal facet of the limiting subdivision.
Since the limiting cells form a face-to-face subdivision of \(P\), exactly two maximal cells,
say \(Q_i\) and \(Q_j\), meet along \(F\).
Moreover, no other maximal cell meets \(\operatorname{relint}(F)\).
By Lemma~\ref{lem:BoundaryLimits},
\(
\operatorname{supp}\nu_\ell
\subset\partial Q_\ell
\)
for every \(\ell=1,\ldots,r.\)
Consequently,
\[
\nu_\ell|_{\operatorname{relint}(F)}=0
\qquad(\ell\neq i,j).
\]
Since \(F\) is an internal facet,
\(\operatorname{relint}(F)\) is disjoint from
\(\partial P.\)
Restricting the global identity \eqref{GlobBdMes}
to $\operatorname{relint}(F)$ therefore gives
\[
\begin{aligned}
0
&=d\sigma|_{\operatorname{relint}(F)}
=\left(\sum_{\ell=1}^r\nu_\ell\right)
  \big|_{\operatorname{relint}(F)}
=\nu_i|_{\operatorname{relint}(F)}
 +\nu_j|_{\operatorname{relint}(F)}.
\end{aligned}
\]
The relative boundary
\(F\setminus\operatorname{relint}(F)\) is contained in the codimension-two skeleton of the subdivision.
It therefore has zero \(\mathcal H^{n-1}\)-measure.
By \eqref{NoCodim2}, neither \(\nu_i\) nor \(\nu_j\) assigns mass to this set.
Thus the preceding identity extends to the entire facet:
\begin{equation}\label{eq:BdMes2}
\nu_i|_F+\nu_j|_F=0.
\end{equation}

To identify the individual restrictions, choose affine coordinates \((z,s)\) such that the affine span \(A\) of \(F\) is \(\{s=0\}\) and \(Q_i\subset\{s\geq0\}\).
For any globally defined nonnegative smooth convex function \(h\) on \(A\), set
\[
\eta_\varepsilon(z,s)=\max\{0,h(z)-s/\varepsilon\}.
\]
The purpose of this test function is to concentrate its contribution on the facet \(F.\)

Indeed, on \(Q_i\) we have \(0\leq \eta_\varepsilon(z,s)\leq h(z)\), and \(\eta_\varepsilon=h\) on \(F\).
Since \(Q_i\) is compact, there exists \(H<\infty\) such that \(h(z)\leq H\) on \(Q_i\).
Moreover,
\(\eta_\varepsilon(z,s)=0\)  whenever \(s\geq \varepsilon H\). 
Thus the restriction of \(\eta_\varepsilon\) to \(Q_i\) is supported in a shrinking neighborhood of \(F\).

Although \(\eta_\varepsilon\) need not be smooth,
inequality \eqref{ineq:LocConv} remains valid for this function.
Indeed, for each fixed \(\varepsilon>0\),
let
\(
\eta_{\varepsilon,\delta}
=\eta_\varepsilon*\chi_\delta,
\)
where \(\chi_\delta\) is a standard nonnegative smooth mollifier.
These functions are smooth, nonnegative, and convex, and converge uniformly to \(\eta_\varepsilon\) on a compact neighborhood
of \(Q_i\) as \(\delta\downarrow0\).
Since both measures appearing in \eqref{ineq:LocConv} are finite, 
passing to the limit \(\delta\downarrow0\) shows that \eqref{ineq:LocConv} also holds for \(\eta_\varepsilon\).

For every \(x\in Q_i\setminus F\), the normal coordinate satisfies \(s>0\).
Hence
\(
\eta_\varepsilon(x)\rightarrow0\) as \(\varepsilon\downarrow0\).
On the other hand,
\(\eta_\varepsilon|_F=h\) for every \(\varepsilon>0\).
Consequently,
\(
\eta_\varepsilon
\rightarrow h\mathbf 1_F\) pointwise on \(Q_i\).
Since \(0\leq\eta_\varepsilon\leq h\) on \(Q_i\) and \(h\) is bounded there,
dominated convergence gives
\[
\lim_{\varepsilon\downarrow0}
\int_{Q_i}\eta_\varepsilon\,dx
=
\int_{Q_i}h\mathbf 1_F\,dx=0,
\]
because \(F\) has zero \(n\)-dimensional Lebesgue measure.

Similarly, since \(\nu_i\) is a finite signed Radon measure supported on \(\partial Q_i\), dominated convergence
with respect to its total variation \(|\nu_i|\) yields
\[
\lim_{\varepsilon\downarrow0}
\int_{\partial Q_i}
\eta_\varepsilon\,d\nu_i
=
\int_F h\,d\nu_i.
\]
Applying \eqref{ineq:LocConv} to $\eta_\varepsilon$
and passing to the limit, we obtain
\(
\int_F h\,d\nu_i\geq0.
\)
The same argument on \(Q_j\) with \(-s\) in place of \(s\) gives \(\int_F h\,d\nu_j\geq0\).
Their sum vanishes by \eqref{eq:BdMes2}, and hence
\begin{equation}\label{eq:BdMes3}
\int_F h\,d\nu_i=\int_F h\,d\nu_j=0.
\end{equation}

For any \(g\in C_c^\infty(A)\), choose
\[
M\geq
\max\left\{
\|g\|_\infty,\,
\frac{1}2\sup_{z\in\R^{n-1}}
\|D^2g(z)\|
\right\}.
\]
Set
\(q(z)=M(1+|z|^2)\).
Then both \(q\) and \(q+g\) are globally nonnegative and convex. Indeed,
\(
q(z)+g(z)\geq M-\|g\|_\infty\geq0,
\)
and
\[
D^2(q+g)(z)=2MI+D^2g(z)\geq0,
\]
where the last inequality follows from
\[
v^TD^2(q+g)(z)v
\geq
\left(2M-\|D^2g(z)\|\right)
|v|^2
\geq0
\]
for every \(v\in\mathbb R^{n-1}\).
Applying \eqref{eq:BdMes3} to \(q\) and \(q+g\), we obtain
\[
\int_F q\,d\nu_i=0, \qquad
\int_F(q+g)\,d\nu_i=0.
\]
Subtracting these identities gives
\(
\int_F g\,d\nu_i=0.
\)
Since \(g\in C_c^\infty(A)\) was arbitrary,
we conclude that $\nu_i|_F=0$.
The same argument applies to $\nu_j$.
Consequently, 
\begin{equation}\label{BoundCancel}
\nu_i|_F=\nu_j|_F=0.
\end{equation}
We have shown that the restriction of each limiting measure to every internal facet vanishes.
By Lemma~\ref{lem:BoundaryLimits}, each \(\nu_i\) is supported on \(\partial Q_i\) and assigns no mass to
the codimension-two skeleton.
Consequently, \(\nu_i\) is supported on the external boundary \(\partial Q_i\cap\partial P\).
Away from the codimension-two skeleton, each external facet belongs to exactly one maximal cell.
Thus, restricting the global identity
\(
\sum_{i=1}^r\nu_i=d\sigma
\)
to the external facets of \(Q_i\), we obtain
\begin{equation}\label{BdMeasFinal}
\nu_i=d\sigma\big|_{\partial Q_i\cap\partial P}.
\end{equation}
The preceding argument applies to every
weakly convergent subsequence of
\(\{\nu_{i,k}\}_k\) and identifies its limit
uniquely as \(d\sigma|_{\partial Q_i\cap\partial P}.\)
By the compactness established in Lemma~\ref{lem:BoundaryLimits}, every subsequence admits
a further weakly convergent subsequence.
Since all such limits coincide, the entire
sequence converges weakly:
\(
\nu_{i,k}\rightharpoonup
d\sigma|_{\partial Q_i\cap\partial P}.
\)
Finally, Proposition~\ref{prop:Taylor} gives
\[
B_{i,k}(\eta)
\longrightarrow
\int_{\partial Q_i\cap\partial P}
\eta\,d\sigma
\]
for every smooth test function \(\eta\) defined near \(P\).

%Sec5.4
\subsection{Step 4. Continuous convex tests}\label{sec:Step4}

For a continuous convex function \(\eta\) on \(P\), we control the error on cubes contained in \(P\) by the following estimate.

\begin{lem}\label{lem:Final}
Let \(A_k=\{\bs a\in (\Z/k)^n:C_k(\bs a)\subset P\}\). For \(\bs a\in A_k\), the midpoint error
\[
e_k(\bs a):=\int_{C_k(\bs a)}\eta(x)\,dx-\frac{\eta(\bs a)}{k^n}
\]
is nonnegative, and
\[
k\sum_{\bs a\in A_k}e_k(\bs a)\longrightarrow0.
\]
\end{lem}
\begin{proof}
The point \(\bs a\) is the barycenter of \(C_k(\bs a)\), so Jensen's inequality gives \(\eta(\bs a)\leq k^n\int_{C_k(\bs a)}\eta\,dx\).
For the sum, we follow the telescoping argument of \cite[Appendix~A, Step~4]{LSY26} with the constant sequence \(f_k=f=\eta\). In the notation of that argument, \(k\sum_{\bs a\in A_k}e_k(\bs a)=-\mathcal A_k(\eta)\).

Set \(E_k(\bs a)=k^ne_k(\bs a)\). We use the \(\ell^\infty\)-norm and define the modulus of continuity of \(\eta\) on \(P\) by
\[
\omega_\eta(t):=\sup\left\{
|\eta(x)-\eta(y)|:
x,y\in P,\ \|x-y\|_\infty\leq t
\right\}.
\]
Since \(\eta\) is continuous on the compact set \(P\), we have \(\omega_\eta(t)\to 0\) as \(t\downarrow 0\).
Let
\[
A_k^{\mathrm{in}}=\{\bs a\in P_k:d_\infty(\bs a,\partial P)\geq 1/k\}\subset A_k.
\]
If \(\bs a\in A_k\setminus A_k^{\mathrm{in}}\), then \(d_\infty(\bs a,\partial P)<1/k\). 
Since every point \(x\in C_k(\bs a)\) satisfies \(\|x-\bs a\|_\infty\leq 1/(2k)\), 
we have
\[
d_\infty(x,\partial P)<\frac{3}{2k}.
\]
Consequently, the cubes centered at points of \(A_k\setminus A_k^{\mathrm{in}}\) are contained in the \(3/(2k)\)-neighborhood of 
\(\partial P\), with respect to the \(\ell^\infty\)-norm. 
Since \(P\) is a fixed polytope, this neighborhood has volume \(O(k^{-1})\). 
The cubes have pairwise disjoint interiors and volume \(k^{-n}\), and therefore
\(
\#(A_k\setminus A_k^{\mathrm{in}})
\leq C_P k^{n-1}.
\)
Since \(\|x-\bs a\|_\infty\leq1/(2k)\) for every \(x\in C_k(\bs a)\), it follows that
\[
0\leq E_k(\bs a)
=k^n\int_{C_k(\bs a)}(\eta(x)-\eta(\bs a))\,dx
\leq\omega_\eta(1/(2k)).
\]
As a result, we obtain 
\begin{equation}\label{Shallow}
k^{1-n}\sum_{\bs a\in A_k\setminus A_k^{\mathrm{in}}}E_k(\bs a)
\leq C_P\,\omega_\eta(1/(2k))\longrightarrow0.
\end{equation}

For \(\bs a\in A_k^{\mathrm{in}}\) and \(\|u\|_\infty\leq 1/k\), define
\[
h_{\bs a}(u)=\eta(\bs a+u)+\eta(\bs a-u)-2\eta(\bs a).
\]
This function is convex and nonnegative, and \(h_{\bs a}(0)=0\). Symmetry of the cube, up to its boundary, gives
\begin{equation}\label{eq:Int_Ek(a)}
E_k(\bs a)=\frac{k^n}{2}\int_{C_k(0)}h_{\bs a}(u)\,du.
\end{equation}
Write \(V_k=\{(\varepsilon_1/k,\ldots,\varepsilon_n/k):\varepsilon_j\in\{-1,1\}\}\).
The vertices of the closed cube \(\overline{C_k(0)}\) are \(v/2\) for \(v\in V_k\). 
Since \(h_{\bs a}\) is convex, its maximum on the closed cube \(C_k(0)\) is attained at a vertex. 
Every vertex is of the form \(v/2\), where \(v\in V_k\). Moreover, convexity and \(h_{\bs a}(0)=0\) imply
\[
h_{\bs a}(v/2)
\leq \frac12h_{\bs a}(v)+\frac{1}{2}h_{\bs a}(0)
=\frac{1}{2}h_{\bs a}(v).
\]
Combining these observations with \eqref{eq:Int_Ek(a)}, we obtain
\begin{align}\label{A7}
E_k(\bs a)
&\leq \frac12\max_{v\in V_k}h_{\bs a}(v/2)
\leq \frac14\max_{v\in V_k}h_{\bs a}(v)
\leq \frac14\sum_{v\in V_k}h_{\bs a}(v).
\end{align}

Fix \(v\in V_k\) and define \(\delta_v\eta(\bs a):=\eta(\bs a)-\eta(\bs a-v).\)
Since \(\bs a\in A_k^{\mathrm{in}}\) and \(\|v\|_\infty=1/k\), the points \(\bs a+v\) and \(\bs a-v\) belong to \(P\). Then
\[
\begin{aligned}
h_{\bs a}(v)
&=\eta(\bs a+v)+\eta(\bs a-v)-2\eta(\bs a)\\
&=\delta_v\eta(\bs a+v)-\delta_v\eta(\bs a).
\end{aligned}
\]
Notice that all the values appearing here are well-defined,
since \(\bs a\in A_k^{\mathrm{in}}\) and \(\|v\|_\infty=1/k\) imply \(\bs a\pm v\in P\).
We decompose \(A_k^{\mathrm{in}}\) into maximal lattice chains in the direction \(v\), each of the form
\(
\Gamma=\{\bs a_0, \bs a_0+v,\ldots, \bs a_0+Nv\}.
\)
Along such a chain, the preceding identity gives
\[
\begin{aligned}
\sum_{\ell=0}^{N}h_{\bs a_0+\ell v}(v)
&=
\sum_{\ell=0}^{N}
\bigl[
\delta_v\eta(\bs a_0+(\ell+1)v)
-\delta_v\eta(\bs a_0+\ell v)
\bigr]\\
&=
\delta_v\eta(\bs a_0+(N+1)v)
-\delta_v\eta(\bs a_0),
\end{aligned}
\]
where all the intermediate terms cancel.
Since
\[
|\delta_v\eta(\bs a)|
=
|\eta(\bs a)-\eta(\bs a-v)|
\leq \omega_\eta(1/k)
\]
whenever \(\bs a, \bs a-v\in P\), we obtain
\[
0\leq
\sum_{\bs a\in\Gamma}h_{\bs a}(v)
\leq 2\omega_\eta(1/k).
\]
In particular, this bound is independent of the
length of the chain.

It remains to estimate the number of maximal chains.
Each chain has a unique initial point \(\bs a_0\) satisfying
\( \bs a_0\in A_k^{\mathrm{in}}\) and \(\bs a_0-v\notin A_k^{\mathrm{in}}\).
We claim that
\[
d_\infty(a_0,\partial P)\leq \frac{2}{k}.
\]
Indeed, if \(\bs a_0-v\notin P\), the segment joining
\(\bs a_0-v\) to \(\bs a_0\) meets \(\partial P\), and hence
\[
d_\infty(\bs a_0,\partial P)
\leq \|v\|_\infty=\frac1k.
\]
Otherwise, $\bs a_0-v\in P\setminus A_k^{\mathrm{in}}$,
so
\(
d_\infty(\bs a_0-v,\partial P)<1/k.
\)
Since the distance function is $1$-Lipschitz,
\[
\begin{aligned}
d_\infty(\bs a_0,\partial P)
&\leq d_\infty(\bs a_0-v,\partial P)
       +\|v\|_\infty
<\frac2k.
\end{aligned}
\]
Thus every maximal chain begins at a lattice point
in the \(2/k\)-boundary layer of \(P\).
Since \(P\) is a fixed polytope, this boundary layer
contains \(O(k^{n-1})\) lattice points. Moreover,
distinct maximal chains have distinct initial points.
Consequently, the number of maximal chains in the
direction \(v\) is \(O(k^{n-1})\).

Summing the preceding telescoping estimate over all
maximal chains, we obtain
\[
0\leq
\sum_{\bs a\in A_k^{\mathrm{in}}}h_{\bs a}(v)
\leq C_P k^{n-1}\omega_\eta(1/k).
\]
Finally, summing over the \(2^n\) directions
\(v\in V_k\) and using \eqref{A7}, we conclude that
\[
\begin{aligned}
0
&\leq
\frac{1}{k^{n-1}}
\sum_{\bs a\in A_k^{\mathrm{in}}}E_k(\bs a)
\leq
\frac{1}{4k^{n-1}}
\sum_{v\in V_k}
\sum_{\bs a\in A_k^{\mathrm{in}}}h_{\bs a}(v)
\leq C_{P,n}\omega_\eta(1/k)
\longrightarrow0.
\end{aligned}
\]
Together with the shallow-interior estimate \eqref{Shallow}, this proves
\[
k\sum_{\bs a\in A_k}e_k(\bs a)\longrightarrow0,
\]
as required.
\end{proof}

%Proof of Main Thm
\begin{proof}[Completion of the proof of Theorem~\ref{thm:main}]
Extend \(\eta\) continuously to \(\R^n\), and use \(e_k(\bs a)\) for the same midpoint difference on cubes meeting \(\partial Q_{i,k}\).
Let \(\omega_\eta\) now denote the modulus of continuity of this extension on a fixed compact neighborhood containing all the relevant cubes, with respect to the \(\ell^\infty\)-norm. On each such cube,
\[
|e_k(\bs a)|\leq k^{-n}\omega_\eta(1/(2k)).
\]
For \(\mathcal I_{i,k}=\{\bs a\in (\Z/k)^n:C_k(\bs a)\subset Q_{i,k}\}\), the center lies in the interior of \(Q_{i,k}\), so \(w_{i,k}(\bs a)=1\).
All other cubes with nonzero weight for this cell meet \(\partial Q_{i,k}\). They lie within Euclidean distance \(\sqrt n/k\) of that boundary, so the volume bound \eqref{eq:UniformTubularConvex} and disjointness of the cubes give \(O(k^{n-1})\) such centers.
By the definitions of \(B_{i,k}\) and \(\nu_{i,k}\), we have
\[
\int_{\mathbb R^n}\eta\,d\nu_{i,k}
-B_{i,k}(\eta)
=
2k\sum_{\bs a\in A_{i,k}}
w_{i,k}(\bs a)e_k(\bs a), \qquad A_{i,k}:=P_k\cap Q_{i,k}.
\]
We divide this sum into the contributions from \(\mathcal I_{i,k}\) and its complement in \(A_{i,k}\). 
If \(\bs a\in \mathcal I_{i,k}\), then the cube \(C_k(\bs a)\) is contained in \(Q_{i,k}\), and hence \(w_{i,k}(\bs a)=1\). 
Therefore,
\begin{align}\label{eq:Difference}
%\begin{split}
\int_{\R^n}\eta\,d\nu_{i,k}
-B_{i,k}(\eta)
& =
2k\sum_{\bs a\in \mathcal I_{i,k}}e_k(\bs a)
+
2k\sum_{\bs a\in A_{i,k}\setminus \mathcal I_{i,k}}
w_{i,k}(\bs a)e_k(\bs a).
%\end{split}
\end{align}
We denote the second term by \(R_{i,k}^{\partial}(\eta)\). 
Every cube contributing to this remainder meets \(\partial Q_{i,k}\). 
Since the number of such cubes is \(O(k^{n-1})\), and 
\(|e_k(\bs a)|\leq k^{-n}\omega_\eta(1/(2k))\),
we obtain
\[
\begin{aligned}
|R_{i,k}^{\partial}(\eta)|
&\leq
2k\cdot Ck^{n-1}\cdot
k^{-n}\omega_\eta(1/(2k))\\
&\leq C'\omega_\eta(1/(2k))
\longrightarrow 0.
\end{aligned}
\]
As \(\mathcal I_{i,k}\subset A_k\), Lemma~\ref{lem:Final} gives
\[
0\leq k\sum_{\bs a\in\mathcal I_{i,k}}e_k(\bs a)
\leq k\sum_{\bs a\in A_k}e_k(\bs a)\longrightarrow0.
\]
Thus both terms on the right of \eqref{eq:Difference} tend to zero. The weak convergence to the measure in \eqref{BdMeasFinal} now yields
\[
B_{i,k}(\eta)\longrightarrow\int_{\partial Q_i\cap\partial P}\eta\,d\sigma,
\]
which proves \eqref{lim:B_{i,k}_ver2} for continuous convex tests.
\end{proof}

\vskip 4pt

\noindent{\bf{Acknowledgements.}}
The author thanks Yi Yao for introducing him to this topic and for sharing an earlier version of \cite{LSY26}.
In developing the proof of Theorem \ref{thm:main}, the author used ChatGPT for exploratory discussions on possible approaches. The author independently verified the resulting argument and takes full responsibility for its correctness.
This work was partially supported by JSPS KAKENHI Grants JP22K03316 and JP24KK0252.

\bibliographystyle{alpha}
\bibliography{QssD}

\end{document}